\documentclass[12pt]{amsart}

\usepackage[utf8]{inputenc}
\usepackage[T1]{fontenc}
\usepackage{amsmath,amssymb,amsthm}
\usepackage{hyperref}

\theoremstyle{plain}
\newtheorem{theorem}{Theorem}[section]
\newtheorem{proposition}[theorem]{Proposition}
\newtheorem{lemma}[theorem]{Lemma}
\newtheorem{corollary}[theorem]{Corollary}
\newtheorem{fact}[theorem]{Fact}
\newtheorem{maintheorem}{Theorem}

\newtheorem*{thm*}{Theorem}

\theoremstyle{definition}
\newtheorem{definition}[theorem]{Definition}
\newtheorem{question}[theorem]{Question}

\theoremstyle{remark}
\newtheorem{remark}[theorem]{Remark}

\newcommand{\wstar}{$\mathrm{W}^*$}
\newcommand{\cU}{\mathcal{U}}

\newcommand{\bA}{\mathbf{A}}

\newcommand{\tp}{\operatorname{tp}}
\newcommand{\Ad}{\operatorname{Ad}}
\newcommand{\Th}{\operatorname{Th}}

\newcommand{\bbZ}{\mathbb{Z}}

\newcommand{\bbR}{\mathbb{R}}
\newcommand{\bbC}{\mathbb{C}}
\newcommand{\bbN}{\mathbb{N}}

\newcommand{\ima}{\operatorname{Im}}

\newcommand{\dminus}{
\buildrel\textstyle\ .\over{\hbox{
\vrule height3pt depth0pt width0pt}{\smash-}
}}
\def\vp{\varphi}

\newcommand{\IIone}{$\mathrm{II}_{1}$ }
\newcommand{\IIIone}{$\mathrm{III}_{1}$ }
\newcommand{\Thu}{\operatorname{Th}_{\forall}}
\newcommand{\TB}[1]{\mathrm{S}_{#1}}
\newcommand{\vnt}{\mathbin{\overline{\otimes}}}
\newcommand{\Vt}{\widetilde{V}}
\newcommand{\pre}[1]{1^{\frown} #1}
\newcommand{\bfm}{\mathbf{m}}
\newcommand{\bfn}{\mathbf{n}}
\newcommand{\Rinf}{\mathcal{R}_{\infty}}
\newcommand{\TR}{T_{\Rinf}}
\newcommand{\cE}{\mathcal{E}}
\newcommand{\cA}{\mathcal{A}}
\newcommand{\Tw}{T_{\mathrm{W}^{*}}}
\newcommand{\Tiii}{T_{\mathrm{III}_{1}}}
\newcommand{\Sym}{\mathfrak{S}_{\infty}}
\newcommand{\LW}{L_{\mathrm{W}^{*}}}
\newcommand{\cP}{\mathcal{P}}
\newcommand{\tr}{\operatorname{tr}}
\newcommand{\Mat}[1]{M_{#1}(\bbC)}
\newcommand{\bB}{\mathbf{B}}

\begin{document}

\title{Theories of III$_1$ Factors}

\author{Jananan Arulseelan}

\address{Department of Mathematics, Iowa State University, 396 Carver Hall, 411 Morrill Road, Ames, IA 50011, USA}
\email{jananan@iastate.edu}
\urladdr{https://sites.google.com/view/jananan-arulseelan}


\begin{abstract}
    We study theories of $\mathrm{III}_{1}$ factors in the model theory framework of Ando, the author, Goldbring, Hart, and Sinclair.  We give an effective axiomatization of the class of $\mathrm{III}_{1}$ factors and explicit $\forall\exists$-axioms for non-fullness of $\mathrm{III}_{\lambda}$ factors for $0 < \lambda \leq 1$ and for tensorial absorption of Powers factors by separable $\mathrm{III}_{1}$ factors.  The latter axioms give a stratification of the space of theories of $\mathrm{III}_{1}$ factors in terms of the asymptotic ratio set.  We show that there are infinitely many distinct universal theories of $\mathrm{III}_{1}$ factors and that the theory of $\mathrm{III}_{1}$ factors is effectively enumerable but undecidable among other computability-theoretic results.  Answering a question of Goldbring and Houdayer, we show that there are continuum many distinct complete theories of $\mathrm{III}_{1}$ factors.  In fact, there are continuum many such theories even among non-full $\mathrm{III}_{1}$ factors absorbing no Powers factor and having a common universal theory.  Finally, we complete an argument of Farah, Jekel, and Pi showing that no complete theory of a $\mathrm{III}_{1}$ factor is model complete.
\end{abstract}

\maketitle

\tableofcontents

\section{Introduction}\label{sec:intro}

The discovery of distinct theories of \IIone factors in the 2010s closely paralleled that of distinct isomorphism types of \IIone factors in the 1940s through 1960s.  Murray and von Neumann used property $\Gamma$ to distinguish $\mathcal{R}$ from $L(F_2)$ with Dixmier and Lance later producing a factor with property $\Gamma$ that is not McDuff.  Later McDuff produced continuum many isomorphism classes~\cite{McD69}.  Farah, Hart, and Sherman, who developed the model theory of operator algebras in continuous logic~\cite{FHS13, FHS14}, used property $\Gamma$ and McDuffness to show that there are at least 3 theories of \IIone factors \cite{FHS14b}. Boutonnet, Chifan, and Ioana showed that McDuff’s family actually witnessed continuum many distinct theories~\cite{BCI17}.

Progress on the analogous problem of finding distinct theories of \IIIone factors has been less parallel.  Goldbring and Houdayer showed via ultraproducts that the class of \IIIone factors is $\forall\exists$-axiomatizable but did not exhibit such a theory \cite{GH22}.  In the same paper, they showed that there are at least 3 distinct theories of \IIIone factors and asked if there are continuum many.  To our knowledge, no further progress has been made on this problem since.

In Section~\ref{sec:axiomatizations}, we give an effective axiomatization of \IIIone factors by expressing the Connes–St\o rmer transitivity theorem in the language of \cite{AAGHS26}, answering a challenge posed in \cite[Remarks 8.10(2)]{AAGHS26}.  We also give explicit $\forall\exists$-axioms for non-fullness of $\mathrm{III}_{\lambda}$ factors for $0 < \lambda \leq 1$, answering a request in \cite[Remark 4.12]{GH22}.  In Sections~\ref{subsec:eigen} and~\ref{sec:absorb}, for $0 < \mu < 1$ we give $\forall\exists$-sentences expressing the existence of approximately central eigenoperators of the modular group with eigenvalue $\mu$, and for a \IIIone factor $M$ we let $\cE(M)$ be the set of $\mu$ for which these sentences hold.  Using a theorem of Golodets \cite[Theorem 4.32]{AH14}, we show that $\cE(M)$ is precisely the set of $\lambda$ for which $M \cong M \vnt \mathcal{R}_{\lambda}$ whenever $M$ is separable.  Consequently, tensorial absorption of a given Powers factor, or of $\Rinf$, depends only on the theory of such a factor and is $\forall\exists$-axiomatizable relative to the \IIIone factors.  Moreover, $\cE(M)$ is either empty, of the form $\{\nu^{k} : k \geq 1\}$, or all of $(0,1)$.

In Section~\ref{sec:consequences}, we combine these axiomatizations with the failure of the $\Rinf$-embedding problem established by the author, Goldbring, and Hart \cite{AGH24} and with Marrakchi's theorem on the existence of copies of $\Rinf$ with expectation \cite{Ma20}.  The basic observation is that every effectively enumerable set of conditions satisfied by a \IIIone factor with QWEP is also satisfied by one without QWEP.  We show that the full and non-full \IIIone factors each have infinitely many distinct universal theories and that the theories of \IIIone factors and of non-full \IIIone factors are effectively enumerable but undecidable.  Moreover, the theories of \IIIone factors with QWEP form a closed nowhere dense set, while the low theories of \IIIone factors without QWEP that admit low presentations are dense.  For each possible value of $\cE(M)$, there are infinitely many distinct universal theories of \IIIone factors realizing that value, and their common theory is undecidable.  The class of \IIIone factors $M$ with $\cE(M) = (0,1)$ is effectively axiomatizable.  If $\cE(M) = \{\nu^{k} : k \geq 1\}$, then the theory of $M$ computes $\nu$.  We also show that neither non-fullness nor tensorial absorption of Powers factors can be axiomatized by universal or existential sentences relative to the \IIIone factors.

In Section~\ref{sec:continuum}, we answer \cite[Question 4.9]{GH22} in the affirmative by showing that there are continuum many complete theories of \IIIone factors.  Goldbring and Houdayer had shown this for $\mathrm{III}_{\lambda}$ factors for all $\lambda \in (0,1)$ \cite[Theorem 4.8]{GH22}, so this was the remaining case.  For a fixed separable full \IIIone factor $N$, we show that $\lambda$ is the largest element of $\cE(N \vnt \mathcal{R}_{\lambda})$, so these factors already have pairwise distinct theories.  By tensoring McDuff's family with $N$ and combining the invariants of Boutonnet, Chifan, and Ioana with a theorem of Houdayer, Marrakchi, and Verraedt, we obtain continuum many complete theories of non-full \IIIone factors $M$ with $\cE(M) = \emptyset$, all with the universal theory of $N$.  Choosing $N$ with or without QWEP gives two such families.  We do not know whether every other possible value of $\cE(M)$ is realized by continuum many complete theories (Question~\ref{q:rinf}).

In Section~\ref{sec:mc}, we complete the argument of Farah, Jekel, and Pi \cite[Section 6.3]{FJP26} showing that no complete theory of a \IIIone factor is model complete.  By working directly with their spectral gap estimates in the language $\LW$, we avoid the need to establish the definability of the relative commutants appearing in their argument.  We also show that their argument goes through for $\mathrm{III}_{\lambda}$ factors for $0 < \lambda < 1$ under the analogue of their hypothesis in the tracial case: if $(\Mat{2} \vnt M, \tr_{2} \otimes \vp)$ embeds into $(M, \vp)^{\cU}$, then $\Th(M, \vp)$ is not model complete.  In particular, this applies to every faithful normal state on a separable McDuff type $\mathrm{III}_{\lambda}$ factor.

\subsection*{Acknowledgements}

The author thanks Isaac Goldbring and Bradd Hart for several useful conversations on the main topics of this paper over the years.

\subsection*{AI Disclaimer} 

None of the ideas in this paper are due to AI/LLMs or interactions therewith.  During a correctness check, GPT-6 Astra pointed out the importance of the separability assumption in the first part of Remark~\ref{rem:ec}.  As always, the author wrote this paper and is responsible for its correctness.

\subsection{Preliminaries}\label{sec:prelim}

A \wstar-probability space $(M, \vp)$ consists of a $\sigma$-finite von Neumann algebra $M$ and a faithful normal state $\vp$ on $M$.  We use the norms
\[
    \|x\|_{\vp} = \vp(x^{*} x)^{1/2} \qquad \text{and} \qquad \|x\|_{\vp}^{\#} = \left(\frac{\vp(x^{*} x) + \vp(x x^{*})}{2}\right)^{1/2}.
\]

Following standard notation for the bimodule action on the predual, for a normal functional $\psi$ on $M$ and $a, b \in M$ we write $(a \psi b)(x) = \psi(b x a)$.

Recall that an element $a \in M$ is \textbf{right $K$-bounded} if $\|b a\|_{\vp} \leq K \|b\|_{\vp}$ for all $b \in M$, equivalently $a \vp a^{*} \leq K^{2} \vp$ \cite[Lemma 2.11]{AG26}.  It is \textbf{totally $K$-bounded} if $\|a\| \leq K$ and both $a$ and $a^{*}$ are right $K$-bounded \cite[Section 2.2]{AAGHS26}.  We write $\TB{K}(M, \vp)$ for the set of totally $K$-bounded elements and recall that these are the sorts of the language $\LW$ of \cite[Section 6]{AAGHS26} for $K \in \bbN$.  Continuous model theories for $\sigma$-finite von Neumann algebras were first studied by Dabrowski~\cite{Dab19}; we work throughout in the language of~\cite{AAGHS26}.  Note that $\TB{K} = K \TB{1}$, $\TB{K} \subseteq \TB{L}$ for $K \leq L$, and $\TB{K} \TB{L} \subseteq \TB{KL}$ \cite[Lemma 5.6]{AAGHS26}.  Moreover, $\bigcup_{K} \TB{K}$ is strongly dense in $M$ by \cite[Proposition 2.5]{AAGHS26}.  If $a \in \TB{1}$, then $0 \leq a \vp a^{*} \leq \vp$ and $\|a\|_{\vp} \leq 1$.  The operator norm unit ball of the centralizer $M_\varphi$ is contained in $\TB{1}(M,\varphi)$.  If $a \in \TB{K}$ and $y \in M$, then
\begin{equation}\label{eq:twosided}
    \|y a\|_{\vp}^{\#} \leq K \|y\|_{\vp}^{\#} \qquad \text{and} \qquad \|a y\|_{\vp}^{\#} \leq K \|y\|_{\vp}^{\#} ,
\end{equation}
since $\|y a\|_{\vp} \leq K \|y\|_{\vp}$ and $\|(a y)^{*}\|_{\vp} = \|y^{*} a^{*}\|_{\vp} \leq K \|y^{*}\|_{\vp}$ by right boundedness of $a$ and $a^{*}$, while $\|a y\|_{\vp} \leq K \|y\|_{\vp}$ and $\|(y a)^{*}\|_{\vp} \leq K \|y^{*}\|_{\vp}$ as $\|a\| \leq K$.

If $E$ is a $\vp$-preserving normal conditional expectation of $M$ onto a von Neumann subalgebra, then
\begin{equation}\label{eq:expectation}
    E(\TB{K}(M, \vp)) \subseteq \TB{K}(M, \vp) \qquad (K > 0).
\end{equation}
Indeed, $E$ commutes with $\sigma^{\vp}$ by Takesaki’s theorem \cite{Ta72}.  Let $a \in \TB{K}(M, \vp)$.  By \cite[Lemma 2.4]{AAGHS26}, $a$ lies in the domains of $\sigma_{i/2}^{\vp}$ and $\sigma_{-i/2}^{\vp}$, and $\|a\|, \|\sigma_{i/2}^{\vp} (a)\|, \|\sigma_{-i/2}^{\vp} (a)\| \leq K$.  Applying the normal contraction $E$ to the bounded analytic extensions of $t \mapsto \sigma_{t}^{\vp} (a)$ to the strips $0 \leq \pm \ima z \leq 1/2$ shows that $E(a)$ lies in the same domains, with $\sigma_{\pm i/2}^{\vp} (E(a)) = E(\sigma_{\pm i/2}^{\vp} (a))$, so $E(a) \in \TB{K}(M, \vp)$ by \cite[Lemma 2.4]{AAGHS26}.

Throughout, $\cU$ denotes a countably incomplete ultrafilter on an index set $S$; in Section~\ref{sec:axioms} a free ultrafilter on $\bbN$ suffices.  We write $(M^{\cU} , \vp^{\cU})$ for the Ocneanu ultrapower of $(M, \vp)$ and identify $M$ with its diagonal copy in $M^{\cU}$.  The algebra $M^{\cU}$ depends only on $M$ and $\cU$, since the ideal of bounded families tending to zero $*$-strongly along $\cU$ does not involve $\vp$.  For a faithful normal state $\psi$ on $M$ we write $\psi^{\cU}$ for the state $(x_{s})^{\cU} \mapsto \lim_{s \to \cU} \psi(x_{s})$ on $M^{\cU}$.  For a tracial von Neumann algebra $(B, \tau)$, the Ocneanu ultrapower is the tracial ultrapower $B^{\cU}$.

We record some facts that will be used throughout.

\begin{fact}[{\cite[Theorem 6.1]{AAGHS26}}]\label{fact:base}
    There is an effectively enumerable set $\Tw$ of $\LW$-sentences whose models are exactly the \wstar-probability spaces.  For every ultrafilter, the model-theoretic ultraproduct of a family of \wstar-probability spaces is their Ocneanu ultraproduct.
\end{fact}

In particular, the diagonal embeddings into Ocneanu ultrapowers are elementary.

\begin{fact}\label{fact:AH}
    Let $\cU$ be a free ultrafilter on $\bbN$ and let $(M, \vp)$ be a \wstar-probability space.
    \begin{enumerate}
        \item If $M$ is a type \IIIone factor, then $M^{\cU}$ has strictly homogeneous state space: for all faithful normal states $\psi_{1} , \psi_{2}$ on $M^{\cU}$ there is $u \in U(M^{\cU})$ with $u \psi_{1} u^{*} = \psi_{2}$ \cite[Theorem 4.20 and Proposition 3.15]{AH14}. Consequently, the centralizer of $\vp^{\cU}$ in $M^{\cU}$ is a type \IIone factor \cite[Proposition 4.24]{AH14}.
        \item If $M$ has homogeneous state space, that is, for all faithful normal states $\psi_{1} , \psi_{2}$ on $M$ and $\varepsilon > 0$ there is $u \in U(M)$ with $\|u \psi_{1} u^{*} - \psi_{2}\| < \varepsilon$, then $M$ is either $\bbC$ or a type \IIIone factor \cite[Theorem 4.17]{AH14}, which combines \cite{CS78} and \cite{CHS85}, with the separability assumption removed using \cite{HS90}; see \cite[Remark 6.7]{AH14}.
    \end{enumerate}
\end{fact}

\begin{fact}[{\cite[Proposition 2.2(2)]{AG26}}]\label{fact:stateindep}
    Let $M$ be a type \IIIone factor, let $\vp$ and $\psi$ be faithful normal states on $M$, and let $\cU$ be a free ultrafilter on $\bbN$.  Then $(M, \vp)^{\cU}$ and $(M, \psi)^{\cU}$ are isomorphic as \wstar-probability spaces.
\end{fact}

By Fact~\ref{fact:base} and \L{}o\'{s}’s theorem, $(M, \vp)$ and $(M, \psi)$ are therefore elementarily equivalent whenever $M$ is a type \IIIone factor, as observed by Goldbring and Houdayer \cite[Proposition 3.13]{GH22}.  Thus we may simply write $\Th(M)$ and $\Thu(M)$ for the complete and the universal theory of $(M, \vp)$, where $\vp$ is any faithful normal state on $M$.

We also use the following result of Houdayer, Marrakchi, and Verraedt in Section~\ref{sec:continuum}.

\begin{fact}[{\cite[Theorem 4.4]{HMV19}}]\label{fact:HMV}
    Let $N$ be a full $\sigma$-finite factor and $B$ a $\sigma$-finite von Neumann algebra.  For every cofinal ultrafilter $\cU$ on a directed set $I$, that is, $\{i \in I : i \geq i_{0}\} \in \cU$ for every $i_{0} \in I$, the relative commutant of the diagonal copy of $N$ in $(N \vnt B)^{\cU}$ is $B^{\cU}$:
    \[
        N' \cap (N \vnt B)^{\cU} = B^{\cU} .
    \]
\end{fact}

Every countably incomplete ultrafilter $\cU$ on $S$ is cofinal for some directed partial order on $S$.  Indeed, choose $S = S_{0} \supseteq S_{1} \supseteq \cdots$ in $\cU$ with empty intersection, let $\ell(s)$ be the largest $k$ with $s \in S_{k}$, and set $s \preceq t$ if $s = t$ or $\ell(s) < \ell(t)$; then $\{t : t \succeq s\}$ contains $S_{\ell(s) + 1}$.  Since $M^{\cU}$ depends only on $M$ and $\cU$, Fact~\ref{fact:HMV} applies to every countably incomplete $\cU$.

\section{Axiomatizations}\label{sec:axiomatizations}

In this section, we give an effective axiomatization of \IIIone factors (Section~\ref{sec:axioms}), explicit $\forall\exists$-axioms for non-fullness of $\mathrm{III}_{\lambda}$ factors for $0 < \lambda \leq 1$ (Section~\ref{sec:nonfull}), and $\forall\exists$-axioms for tensorial absorption of Powers factors and of $\Rinf$ by separable \IIIone factors (Sections~\ref{subsec:eigen} and~\ref{sec:absorb}).

\subsection{Type \texorpdfstring{$\mathrm{III}_{1}$}{III-1} factors}\label{sec:axioms}

For each integer $n \geq 1$ put $L_{n} = \lceil \sqrt{n + 1} \rceil$.  For $a, b, z \in \TB{1}$ write $v = L_{n} b$ and set
\begin{align*}
    F_{n} (a, b, z) & = \Bigl(\|a\|_{\vp}^{2} + \frac{1}{n}\Bigr) \vp(v^{*} z v) - \vp(a^{*} z a) - \frac{1}{n} \vp(z), \\
    G_{n} (b) & = \max\bigl\{\|v^{*} v - 1\|_{\vp}^{\#} , \|v v^{*} - 1\|_{\vp}^{\#}\bigr\}, \\
    H_{n} (a, b) & = \sup_{z \in \TB{1}} |F_{n} (a, b, z)|.
\end{align*}
Our new axioms are
\begin{equation}\label{eq:theta}
    \sup_{a \in \TB{1}} \inf_{b \in \TB{1}} \max\{G_{n} (b), H_{n} (a, b)\} = 0 \qquad (n \geq 1)
\end{equation}
and
\begin{equation}\label{eq:variance}
    \sup_{a \in \TB{1}} \bigl(\|a\|_{\vp}^{2} - |\vp(a)|^{2}\bigr) = 1.
\end{equation}
These are $\LW$-sentences: $v = L_{n} b$ lies in the sort $\TB{L_{n}}$, and $v^{*} z v$ lies in the sort $\TB{L_{n}^{2}}$ by \cite[Lemma 5.6]{AAGHS26}.  Since $L_{n}$ and $1/n$ are rational and depend effectively on $n$, the sentences \eqref{eq:theta} form an effectively enumerable set.

For $a \in \TB{1}$ and $n \geq 1$ we consider the faithful normal state
\[
    \psi_{a,n} = \Bigl(\|a\|_{\vp}^{2} + \frac{1}{n}\Bigr)^{-1} \Bigl(a \vp a^{*} + \frac{1}{n} \vp\Bigr).
\]
Then $F_{n} (a, b, z) = (\|a\|_{\vp}^{2} + 1/n)((v \vp v^{*})(z) - \psi_{a,n} (z))$, so $H_{n} (a, b) = 0$ says that $v \vp v^{*}$ and $\psi_{a,n}$ agree on $\TB{1}$.

\begin{maintheorem}\label{thm:axioms}
    Let $\Tiii$ be the union of $\Tw$ with the sentences \eqref{eq:theta} for $n \geq 1$ and \eqref{eq:variance}.  Then $\Tiii$ is effectively enumerable, and its models are exactly the \wstar-probability spaces $(M, \vp)$ with $M$ a type \IIIone factor.
\end{maintheorem}

\begin{proposition}\label{prop:satisfies}
    If $M$ is a type \IIIone factor and $\vp$ is a faithful normal state on $M$, then $(M, \vp)$ satisfies \eqref{eq:theta} for every $n \geq 1$ and \eqref{eq:variance}.
\end{proposition}

\begin{proof}
    Fix $a \in \TB{1}$ and $n \geq 1$.  Since $a \vp a^{*} \leq \vp$ and $\|a\|_{\vp} \leq 1$,
    \begin{equation}\label{eq:compare}
        (n + 1)^{-1} \vp \leq \psi_{a,n} \leq (n + 1) \vp.
    \end{equation}
    Let $\cU$ be a free ultrafilter on $\bbN$.  By elementarity it suffices to find witnesses in $(M^{\cU} , \vp^{\cU})$.  The ultrapower state $\psi_{a,n}^{\cU}$ is given by the same formula with $\vp^{\cU}$ in place of $\vp$, so \eqref{eq:compare} persists in $M^{\cU}$.  By Fact~\ref{fact:AH}(1), there is a unitary $u \in M^{\cU}$ with $u \vp^{\cU} u^{*} = \psi_{a,n}^{\cU}$.  By \eqref{eq:compare},
    \[
        u \vp^{\cU} u^{*} \leq (n + 1) \vp^{\cU} , \qquad u^{*} \vp^{\cU} u \leq (n + 1) \vp^{\cU} .
    \]
    Hence $u$ and $u^{*}$ are right $\sqrt{n + 1}$-bounded, so $u \in \TB{L_{n}}(M^{\cU} , \vp^{\cU})$.  So $b = u/L_{n} \in \TB{1}(M^{\cU} , \vp^{\cU})$ satisfies $G_{n} (b) = H_{n} (a, b) = 0$.

    For \eqref{eq:variance}, note that $\|a\|_{\vp}^{2} - |\vp(a)|^{2} \leq \|a\|_{\vp}^{2} \leq 1$ for $a \in \TB{1}$.  The centralizer of $\vp^{\cU}$ is a type \IIone factor by Fact~\ref{fact:AH}(1), so it contains a unitary $w$ with $\vp^{\cU} (w) = 0$, and $w \in \TB{1}(M^{\cU} , \vp^{\cU})$ since $w \vp^{\cU} w^{*} = \vp^{\cU}$.  So the supremum in \eqref{eq:variance} equals $1$ in $(M^{\cU} , \vp^{\cU})$, hence in $(M, \vp)$.
\end{proof}

\begin{proposition}\label{prop:converse}
    If a \wstar-probability space $(M, \vp)$ satisfies \eqref{eq:theta} for every $n \geq 1$ and \eqref{eq:variance}, then $M$ is a type \IIIone factor.
\end{proposition}

\begin{proof}
    Let $\cU$ be a free ultrafilter on $\bbN$ and put $(P, \psi) = (M, \vp)^{\cU}$.  Then $(P, \psi)$ also satisfies \eqref{eq:theta} and \eqref{eq:variance}.  Fix $a \in \TB{1}(P, \psi) \setminus \{0\}$ and $n \geq 1$, and define $\psi_{a,n}$ as above, with $\psi$ in place of $\vp$.  Since $(P, \psi)$ is $\aleph_{1}$-saturated \cite[Proposition 7.6]{BBHU08}, the infimum in \eqref{eq:theta} at $a$ is attained: there is $b \in \TB{1}(P, \psi)$ with $G_{n} (b) = H_{n} (a, b) = 0$.  Then $v = L_{n} b$ is a unitary, and the normal functionals $v \psi v^{*}$ and $\psi_{a,n}$ agree on $\TB{1}(P, \psi)$, hence on each sort $\TB{K}(P, \psi) = K \TB{1}(P, \psi)$.  The union of these sorts is a strongly dense unital $*$-subalgebra of $P$ by \cite[Proposition 2.5 and Lemma 5.6]{AAGHS26}, so by the bicommutant theorem $\psi_{a,n} = v \psi v^{*}$.

    Since $\|a\|_{\psi} > 0$, we have $\psi_{a,n} \to \|a\|_{\psi}^{-2} a \psi a^{*}$ in norm as $n \to \infty$.  In the standard form of $P$ every normal state is a vector state~\cite{Ha75}, and the vectors $a \xi_{\psi}$ with $a \in \bigcup_{K} \TB{K}(P, \psi) = \bigcup_{K} K \TB{1}(P, \psi)$ are dense in the GNS space because $\bigcup_{K} \TB{K}(P, \psi)$ is strongly dense in $P$.  Hence the states $\|a\|_{\psi}^{-2} a \psi a^{*}$ with $a \in \TB{1}(P, \psi) \setminus \{0\}$ are norm dense among the normal states, and so is the unitary orbit of $\psi$.  If $\psi_{1}$ and $\psi_{2}$ are faithful normal states and $\|u \psi u^{*} - \psi_{1}\|, \|w \psi w^{*} - \psi_{2}\| < \varepsilon$, then $\|(w u^{*}) \psi_{1} (w u^{*})^{*} - \psi_{2}\| < 2 \varepsilon$.  By Fact~\ref{fact:AH}(2), $P$ is $\bbC$ or a type \IIIone factor, and \eqref{eq:variance} excludes $P = \bbC$.

    So $P$ is a type \IIIone factor.  The class of \wstar-probability spaces whose underlying algebra is a type \IIIone factor is axiomatizable \cite[Proposition 8.8]{AAGHS26}, see also \cite{GH22}, and $(M, \vp)$ is elementarily equivalent to $(P, \psi)$ by \L{}o\'{s}’s theorem.  Hence $M$ is a type \IIIone factor.
\end{proof}

\begin{proof}[Proof of Theorem~\ref{thm:axioms}]
    By Fact~\ref{fact:base}, $\Tw$ is effectively enumerable.  The sentences \eqref{eq:theta} depend effectively on $n$, so $\Tiii$ is effectively enumerable.  Propositions~\ref{prop:satisfies} and~\ref{prop:converse} identify its models.
\end{proof}

Our axiomatization is $\forall\exists\forall$, while Goldbring and Houdayer showed that there is a $\forall\exists$-axiomatization.  We do not know of a natural such axiomatization, but an effective one can be obtained by enumerating the rational $\forall\exists$-consequences of our axioms.

\subsection{Non-full factors}\label{sec:nonfull}

Here we supply explicit axioms for the class of non-full $\mathrm{III}_{\lambda}$ factors where $0 < \lambda \leq 1$, answering the request in \cite[Remark 4.12]{GH22}.  We first record a general principle, used again in Section~\ref{subsec:eigen}: approximate witnesses commuting approximately with arbitrary finite tuples yield exact witnesses in $M' \cap M^{\cU}$.

\begin{lemma}\label{lem:central}
    Let $(M, \vp)$ be a \wstar-probability space, let $K \geq 1$, and let $\eta(\bar{x})$ be a formula with nonnegative values whose free variables $x_{1} , \ldots, x_{r}$ all have sort $\TB{K}$.  For $m \geq 1$ let
    \[
        \gamma_{m} = \sup_{a_{1} , \ldots, a_{m} \in \TB{1}} \ \inf_{\bar{x}} \max\Bigl\{\eta(\bar{x}), \ \max_{l \leq r, \, j \leq m} \|[x_{l} , a_{j}]\|_{\vp}^{\#}\Bigr\},
    \]
    where the commutators are formed after applying the inclusion maps between the sorts.  Then $(M, \vp)$ satisfies $\gamma_{m} = 0$ for all $m \geq 1$ if and only if, for some countably incomplete ultrafilter $\cU$, there is a tuple $\bar{X}$ from $M' \cap \TB{K}(M^{\cU} , \vp^{\cU})$ with $\eta(\bar{X}) = 0$ in $(M^{\cU} , \vp^{\cU})$.  If these conditions hold and $M$ is separable, then $\bar{X}$ exists for every free ultrafilter $\cU$ on $\bbN$.
\end{lemma}

\begin{proof}
    Suppose that $\bar{X}$ exists.  By elementarity, we have $\gamma_{m} = 0$ for every $m \geq 1$.

    Conversely, suppose that $\gamma_{m} = 0$ for all $m$.  Let $I$ be the set of pairs $(F, k)$ with $F$ a nonempty finite subset of $\TB{1}(M, \vp)$ and $k \geq 1$, directed by $(F, k) \leq (F', k')$ if $F \subseteq F'$ and $k \leq k'$.  For $i = (F, k) \in I$, the sentence $\gamma_{|F|}$ provides a tuple $\bar{x}_{i}$ from $\TB{K}(M, \vp)$ with $\eta(\bar{x}_{i}) < 1/k$ and $\|[x_{i,l} , a]\|_{\vp}^{\#} < 1/k$ for all $l$ and all $a \in F$.  Let $\cU$ be a cofinal ultrafilter on $I$.  It is countably incomplete, since the sets $\{(F, k) \in I : k \geq k_{0}\}$ belong to $\cU$ and have empty intersection.  By Fact~\ref{fact:base}, the families $(x_{i,l})_{i}$ represent elements $X_{l} \in \TB{K}(M^{\cU} , \vp^{\cU})$, and by \L{}o\'{s}’s theorem and the cofinality of $\cU$, $\eta(\bar{X}) = 0$ and $[X_{l} , b] = 0$ for every $b \in \TB{1}(M, \vp)$.

    If $M$ is separable, let instead $\cU$ be any free ultrafilter on $\bbN$.  As $L^{2} (M, \vp)$ is separable, $\TB{1}(M, \vp)$ has a countable subset $C$ that is dense for $\|\cdot\|_{\vp}^{\#}$.  The conditions $\eta(\bar{x}) = 0$ and $\|[x_{l} , c]\|_{\vp}^{\#} = 0$ for $l \leq r$ and $c \in C$ are finitely approximately satisfiable in $(M, \vp)$, hence in $(M^{\cU} , \vp^{\cU})$, and since $(M^{\cU} , \vp^{\cU})$ is $\aleph_{1}$-saturated \cite[Proposition 7.6]{BBHU08}, some tuple $\bar{X}$ from $\TB{K}(M^{\cU} , \vp^{\cU})$ satisfies all of them.  By density of $C$ and \eqref{eq:twosided}, each $X_{l}$ commutes with $\TB{1}(M, \vp)$.

    In both cases, each $X_{l}$ commutes with $\bigcup_{L} \TB{L}(M, \vp) = \bigcup_{L} L \TB{1}(M, \vp)$.  Let $a \in M$.  Since $\bigcup_{L} \TB{L}(M, \vp)$ is strongly dense in $M$, there is a net $(b_{t})_{t}$ in it with $\|a - b_{t}\|_{\vp} \to 0$, and since $X_{l}$ is right $K$-bounded with $\|X_{l}\| \leq K$,
    \[
        \|[X_{l} , a]\|_{\vp^{\cU}} = \|[X_{l} , a - b_{t}]\|_{\vp^{\cU}} \leq 2 K \|a - b_{t}\|_{\vp} \to 0.
    \]
    So $X_{l} \in M'$ for every $l$.
\end{proof}

For $m \geq 1$ consider the sentences
\[
    \delta_{m} = \sup_{a_{1} , \ldots, a_{m} \in \TB{1}} \ \inf_{x \in \TB{1}} \max\Bigl\{|\vp(x)|, \ |\vp(x^{*} x) - 1|, \ \max_{1 \leq j \leq m} \|[x, a_{j}]\|_{\vp}^{\#}\Bigr\}.
\]
These are $\forall\exists$-sentences of $\LW$ that depend effectively on $m$, and they are the sentences $\gamma_{m}$ of Lemma~\ref{lem:central} with $K = 1$ and $\eta(x) = \max\{|\vp(x)|, |\vp(x^{*} x) - 1|\}$.  Their form is inspired by the sentences of Farah, Hart, and Sherman describing property $\Gamma$ for \IIone factors \cite{FHS14b}.

Recall that a factor $M$ is \emph{full} if every bounded net $(x_{i})_{i}$ in $M$ with $\|x_{i} \psi - \psi x_{i}\| \to 0$ for all $\psi \in M_{*}$ admits scalars $\mu_{i}$ with $x_{i} - \mu_{i} \to 0$ strongly \cite{Co74}; see \cite[Section 2.4]{Ma19}.  We use the following standard unitary criterion for non-fullness.

\begin{fact}\label{fact:nonfull}
    Let $M$ be a $\sigma$-finite factor that is not full and let $\vp$ be a faithful normal state on $M$.  For every finite set $F \subseteq M$ and every $\varepsilon > 0$, there is $u \in U(M)$ such that
    \[
        \|u \vp - \vp u\| < \varepsilon, \qquad |\vp(u)| < \varepsilon, \qquad \text{and} \qquad \max_{a \in F} \|[u, a]\|_{\vp}^{\#} < \varepsilon.
    \]
\end{fact}

This is the criterion used in the proof of \cite[Theorem 4.10]{GH22}.  It follows readily from the characterization of fullness in terms of the map $\Ad \colon U(M) \to \operatorname{Aut}(M)$ recalled in \cite[Section 2.4]{Ma19}.

\begin{maintheorem}\label{thm:nonfull}
    Let $(M, \vp)$ be a \wstar-probability space with $M$ a factor.  Then $M$ is not full if and only if $(M, \vp)$ satisfies $\delta_{m} = 0$ for all $m \geq 1$.
\end{maintheorem}

\begin{proof}
    Suppose first that $M$ is not full.  Fix a free ultrafilter $\cU$ on $\bbN$ and let $a_{1} , \ldots, a_{m} \in \TB{1}(M, \vp)$.  The argument in the proof of \cite[Theorem 4.10]{GH22} gives a unitary
    \[
        u \in (M^{\cU})_{\vp^{\cU}}
    \]
    such that $\vp^{\cU} (u) = 0$ and $[u, a_{j}] = 0$ for $1 \leq j \leq m$.  Since $u \in \TB{1}(M^{\cU} , \vp^{\cU})$, the infimum in $\delta_{m}$ at $a_{1} , \ldots, a_{m}$ is zero in $(M^{\cU} , \vp^{\cU})$, hence in $(M, \vp)$ by \L{}o\'{s}’s theorem.  Thus $\delta_{m} = 0$ for all $m \geq 1$.

    Conversely, suppose that $\delta_{m} = 0$ for all $m \geq 1$.  By Lemma~\ref{lem:central}, there is a countably incomplete ultrafilter $\cU$ and an element $X \in M' \cap M^{\cU}$ with $\vp^{\cU} (X) = 0$ and $\vp^{\cU} (X^{*} X) = 1$.  In particular, $X$ is not a scalar.  By Fact~\ref{fact:HMV}, $M$ is not full.
\end{proof}

\subsection{Approximately central eigenoperators}\label{subsec:eigen}

For $0 < \lambda < 1$, let $\omega_{\lambda}$ be the faithful state on $\Mat{2}$ given by $\omega_{\lambda} (b) = (1 + \lambda)^{-1} (b_{11} + \lambda b_{22})$, and let
\[
    (\mathcal{R}_{\lambda} , \vp_{\lambda}) = \bigotimes_{j \geq 1} (\Mat{2}, \omega_{\lambda})
\]
be the Powers factor of type $\mathrm{III}_{\lambda}$ with its product state.  We write $e_{kl}$ for the matrix units of $\Mat{2}$.  Since $\sigma_{t}^{\omega_{\lambda}} = \Ad(h^{it})$ with $h = e_{11} + \lambda e_{22}$, we have $\sigma_{t}^{\omega_{\lambda}} (e_{21}) = \lambda^{it} e_{21}$ for all $t \in \bbR$, and $\sigma_{T}^{\vp_{\lambda}} = \mathrm{id}$ for $T = 2 \pi/|\log \lambda|$.  We write $\Rinf$ for the hyperfinite type \IIIone factor.

Let $(M, \vp)$ be a \wstar-probability space and $\mu > 0$.  We call $x \in M$ a \emph{$\mu$-eigenoperator} of $\sigma^{\vp}$ if $\sigma_{t}^{\vp} (x) = \mu^{it} x$ for all $t \in \bbR$.  The $1$-eigenoperators are the elements of the centralizer $M_{\vp}$.

\begin{definition}\label{def:eigen}
    For $0 < \lambda < 1$ and $m \geq 1$, let
    \[
        \kappa_{\lambda,m} = \sup_{a_{1} , \ldots, a_{m} \in \TB{1}} \ \inf_{b \in \TB{1}} \max\Bigl\{D_{\lambda} (b), \ \max_{1 \leq j \leq m} \|[b, a_{j}]\|_{\vp}^{\#}\Bigr\},
    \]
    where
    \[
        D_{\lambda} (b) = \max\Bigl\{\|b^{2}\|_{\vp}^{\#} , \ \|b^{*} b + b b^{*} - \lambda\|_{\vp}^{\#} , \ \Bigl|\vp(b^{*} b) - \frac{\lambda}{1 + \lambda}\Bigr|\Bigr\}.
    \]
    For a type \IIIone factor $M$, let $\cE(M)$ be the set of $\lambda \in (0,1)$ such that $(M, \vp)$ satisfies $\kappa_{\lambda,m} = 0$ for all $m \geq 1$, where $\vp$ is any faithful normal state on $M$.
\end{definition}

These are $\forall\exists$-sentences of $\LW$ with a single existentially quantified variable, of sort $\TB{1}$ independently of $\lambda$.  The commutators are formed after applying the inclusion maps between the sorts, as in Lemma~\ref{lem:central}, and the sentences $\kappa_{\lambda,m}$ are the sentences $\gamma_{m}$ of that lemma with $K = 1$ and $\eta = D_{\lambda}$.  For $c = b^{*} b + b b^{*}$ we have $(\|c - \lambda\|_{\vp}^{\#})^{2} = \vp(c^{2}) - 2 \lambda \vp(c) + \lambda^{2}$, so $\lambda$ enters only through connectives.  In particular, for rational $\lambda$ the sentences $\kappa_{\lambda,m}$ depend effectively on $m$.  Since $\|1\|_{\vp}^{\#} = 1$ and $|\lambda/(1 + \lambda) - \lambda'/(1 + \lambda')| \leq |\lambda - \lambda'|$, each quantity in $D_{\lambda}$ changes by at most $|\lambda - \lambda'|$ when $\lambda$ is replaced by $\lambda'$.  Hence
\begin{equation}\label{eq:lipschitz}
    \bigl|\kappa_{\lambda,m}^{(M, \vp)} - \kappa_{\lambda',m}^{(M, \vp)}\bigr| \leq |\lambda - \lambda'|
\end{equation}
for every \wstar-probability space $(M, \vp)$, all $m \geq 1$, and all $\lambda, \lambda' \in (0,1)$.  Thus $\cE(M)$ is an elementary invariant of $M$.

The witness $\lambda^{-1/2} b$ is meant to be an approximately central copy of the matrix unit $e_{21}$ of $(\Mat{2}, \omega_{\lambda})$, with $\lambda^{-1} b^{*} b$ and $\lambda^{-1} b b^{*}$ playing the roles of $e_{11}$ and $e_{22}$.  The next lemma shows that exact witnesses are eigenoperators of the modular group.  The key point is that membership in the sort $\TB{1}$ encodes the modular inequality needed for this, so no further quantifier is required.

\begin{lemma}\label{lem:eigen}
    Let $(M, \vp)$ be a \wstar-probability space.
    \begin{enumerate}
        \item Let $x \in M$ and $\mu > 0$.  Then $x$ is a $\mu$-eigenoperator of $\sigma^{\vp}$ if and only if $\vp(x y) = \mu \vp(y x)$ for all $y \in M$.  If this holds, $\mu \leq 1$, and $\|x\| \leq 1$, then $\mu^{1/2} x \in \TB{1}(M, \vp)$.
        \item Let $0 < \lambda < 1$ and let $b \in \TB{1}(M, \vp)$ with $D_{\lambda} (b) = 0$.  Then $\lambda^{-1/2} b$ is a nonzero $\lambda$-eigenoperator of $\sigma^{\vp}$.
    \end{enumerate}
\end{lemma}

\begin{proof}
    (1) Let $h = e_{11} + \mu e_{22} \in \Mat{2}$, let $\omega$ be the faithful state $c \mapsto (1 + \mu)^{-1} \operatorname{Tr}(h c)$ on $\Mat{2}$, and put $P = \Mat{2} \vnt M$, $\theta = \omega \otimes \vp$, and $X = e_{12} \otimes x$.  Then $\sigma_{t}^{\theta} = \Ad(h^{it}) \otimes \sigma_{t}^{\vp}$, so $\sigma_{t}^{\theta} (X) = \mu^{-it} e_{12} \otimes \sigma_{t}^{\vp} (x)$.  Hence $x$ is a $\mu$-eigenoperator of $\sigma^{\vp}$ if and only if $X$ lies in the centralizer of $\theta$, which by a theorem of Pedersen and Takesaki \cite{PT73} means that $\theta(X Y) = \theta(Y X)$ for all $Y \in P$.  For $Y = \sum_{i,j} e_{ij} \otimes y_{ij}$ we have $\theta(X Y) = (1 + \mu)^{-1} \vp(x y_{21})$ and $\theta(Y X) = \mu (1 + \mu)^{-1} \vp(y_{21} x)$, which proves the first assertion.

    If $x$ is a $\mu$-eigenoperator, then $z \mapsto \mu^{iz} x$ is an entire extension of $t \mapsto \sigma_{t}^{\vp} (x)$.  So $x$ lies in the domains of $\sigma_{i/2}^{\vp}$ and $\sigma_{-i/2}^{\vp}$, with $\sigma_{i/2}^{\vp} (x) = \mu^{-1/2} x$ and $\sigma_{-i/2}^{\vp} (x) = \mu^{1/2} x$.  If moreover $\mu \leq 1$ and $\|x\| \leq 1$, then $\|\mu^{1/2} x\|$, $\|\sigma_{i/2}^{\vp} (\mu^{1/2} x)\| = \|x\|$, and $\|\sigma_{-i/2}^{\vp} (\mu^{1/2} x)\| = \mu \|x\|$ are at most $1$, so $\mu^{1/2} x \in \TB{1}(M, \vp)$ by \cite[Lemma 2.4]{AAGHS26}.

    (2) Put $x = \lambda^{-1/2} b$, $p = x^{*} x$, and $q = x x^{*}$.  Then $x^{2} = 0$ and $p + q = 1$ by faithfulness of $\vp$.  As $p q = x^{*} x^{2} x^{*} = 0$, we get $p = p (p + q) = p^{2}$, so $p$ and $q = 1 - p$ are projections.  Hence $x$ is a partial isometry with $x = q x$, and $x \neq 0$ since $\vp(p) = \lambda^{-1} \vp(b^{*} b) = (1 + \lambda)^{-1}$.  As $b$ is right $1$-bounded, $b \vp b^{*} \leq \vp$, so $\omega = \lambda^{-1} \vp - x \vp x^{*}$ is a positive functional, and
    \[
        \omega(q) = \lambda^{-1} \vp(q) - \vp(x^{*} q x) = \lambda^{-1} \bigl(1 - (1 + \lambda)^{-1}\bigr) - \vp(p) = 0.
    \]
    By the Cauchy–Schwarz inequality, $\omega(y q) = \omega(q y) = 0$ for all $y \in M$.  Since $q x = x$, this says that $\lambda^{-1} \vp(y q) = \vp(x^{*} y x) = \lambda^{-1} \vp(q y)$.  So $q \in M_{\vp}$ by \cite{PT73}, and hence $p = 1 - q \in M_{\vp}$.  Replacing $y$ by $x y$ in $\lambda^{-1} \vp(y q) = \vp(x^{*} y x)$ gives $\lambda^{-1} \vp(x y q) = \vp(p y x)$, and as $p, q \in M_{\vp}$, $x p = x$, and $q x = x$, this says that $\vp(x y) = \lambda \vp(y x)$.  By~(1), $x$ is a $\lambda$-eigenoperator.
\end{proof}

\begin{lemma}\label{lem:eigenultra}
    Let $(M, \vp)$ be a \wstar-probability space and let $0 < \lambda < 1$.  Then $(M, \vp)$ satisfies $\kappa_{\lambda,m} = 0$ for all $m \geq 1$ if and only if, for some countably incomplete ultrafilter $\cU$, there is $B \in M' \cap \TB{1}(M^{\cU} , \vp^{\cU})$ with $D_{\lambda} (B) = 0$ in $(M^{\cU} , \vp^{\cU})$.  In this case $\lambda^{-1/2} B$ is a nonzero $\lambda$-eigenoperator of $\sigma^{\vp^{\cU}}$ in $M' \cap M^{\cU}$, and if $M$ is separable, then $\cU$ can be taken to be any free ultrafilter on $\bbN$.
\end{lemma}

\begin{proof}
    Apply Lemma~\ref{lem:central} with $K = 1$ and $\eta = D_{\lambda}$, and Lemma~\ref{lem:eigen}(2) in $(M^{\cU} , \vp^{\cU})$.
\end{proof}

\begin{lemma}\label{lem:tail}
    Let $(P, \rho_{0})$ be a \wstar-probability space, let $0 < \lambda < 1$, and put
    \[
        (Q, \theta) = (P, \rho_{0}) \vnt \bigotimes_{j \geq 1} (\Mat{2}, \omega_{\lambda}).
    \]
    Then $(Q, \theta)$ satisfies $\kappa_{\lambda,m} = 0$ for all $m \geq 1$.
\end{lemma}

\begin{proof}
    Let $b_{j} = \lambda^{1/2} e_{21}^{(j)}$, where $e_{21}^{(j)}$ denotes the copy of $e_{21}$ in the $j$th tensor factor.  By Lemma~\ref{lem:eigen}(1), $b_{j} \in \TB{1}(Q, \theta)$, and a direct computation gives $D_{\lambda} (b_{j}) = 0$.

    Moreover, $b_{j}$ eventually commutes with every element of the algebraic union of the finite tensor products
    \[
        P \vnt \bigotimes_{k = 1}^{n} \Mat{2}.
    \]
    By the strong density of this union and \eqref{eq:twosided}, we have $\|[b_{j} , c]\|_{\theta}^{\#} \to 0$ for every $c \in Q$.  The conclusion follows.
\end{proof}

\subsection{Absorbing Powers factors}\label{sec:absorb}

For a type \IIIone factor $M$ we put
\[
    \cA(M) = \{\lambda \in (0,1) : M \cong M \vnt \mathcal{R}_{\lambda}\}.
\]

Thus
\[
    \cA(M) = r_{\infty} (M) \cap (0,1),
\]
where $r_{\infty} (M)$ is the asymptotic ratio set of Araki and Woods \cite[Definition 6.1]{AW68}.

We now show that $\cA(M) = \cE(M)$ when $M$ is separable.  The key input is a theorem of Golodets, in the form given by Ando and Haagerup.  Let $M$ be a $\sigma$-finite factor with a faithful normal state $\vp$, and let $\cU$ be a free ultrafilter on $\bbN$.  The relative commutant $M' \cap M^{\cU}$ is globally invariant under $\sigma^{\vp^{\cU}}$, by \cite[Theorem 4.1]{AH14} as in the proof of \cite[Theorem 4.32]{AH14}.  Thus, by Takesaki’s theorem \cite{Ta72}, the restriction $\dot{\vp}$ of $\vp^{\cU}$ to $M' \cap M^{\cU}$ is a faithful normal state whose modular group is the restriction of $\sigma^{\vp^{\cU}}$.

\begin{fact}[{Golodets, see \cite[Theorem 4.32]{AH14}}]\label{fact:golodets}
    Let $M$ be a separable type III factor, let $\vp$ be a faithful normal state on $M$, let $\cU$ be a free ultrafilter on $\bbN$, and let $0 < \lambda < 1$.  Then $M \cong M \vnt \mathcal{R}_{\lambda}$ if and only if $\lambda$ is an eigenvalue of the modular operator of $\dot{\vp}$.
\end{fact}

\begin{maintheorem}\label{thm:absorb}
    Let $M$ be a type \IIIone factor.  Then $\cA(M) \subseteq \cE(M)$.  If $M$ is separable, $\vp$ is a faithful normal state on $M$, $\cU$ is a free ultrafilter on $\bbN$, and $0 < \lambda < 1$, then the following are equivalent:
    \begin{enumerate}
        \item $\lambda \in \cE(M)$;
        \item $M' \cap M^{\cU}$ contains a nonzero $\lambda$-eigenoperator of $\sigma^{\vp^{\cU}}$;
        \item $M \cong M \vnt \mathcal{R}_{\lambda}$.
    \end{enumerate}
    In particular, $\cA(M) = \cE(M)$ if $M$ is separable, and if $M_{1}$ and $M_{2}$ are elementarily equivalent separable \IIIone factors, then $M_{1}$ absorbs $\mathcal{R}_{\lambda}$ tensorially if and only if $M_{2}$ does.
\end{maintheorem}

\begin{proof}
    Let $\lambda \in \cA(M)$, let $\pi \colon M \vnt \mathcal{R}_{\lambda} \to M$ be an isomorphism, fix a faithful normal state $\vp_{0}$ on $M$, and put $\psi = (\vp_{0} \otimes \vp_{\lambda}) \circ \pi^{-1}$.  Then $(M, \psi)$ is isomorphic to $(M, \vp_{0}) \vnt \bigotimes_{j \geq 1} (\Mat{2}, \omega_{\lambda})$, which satisfies $\kappa_{\lambda,m} = 0$ for all $m \geq 1$ by Lemma~\ref{lem:tail}.  So $\lambda \in \cE(M)$.  This proves $\cA(M) \subseteq \cE(M)$, and in particular (3) implies (1).

    Now suppose that $M$ is separable.  If (1) holds, then Lemma~\ref{lem:eigenultra} gives a nonzero $\lambda$-eigenoperator of $\sigma^{\vp^{\cU}}$ in $M' \cap M^{\cU}$, so (2) holds.  If (2) holds, let $X$ be such an eigenoperator, let $\xi$ be the cyclic and separating vector of the GNS representation of $\dot{\vp}$, and let $\Delta$ be the modular operator of $\dot{\vp}$.  Then $\Delta^{it} X \xi = \sigma_{t}^{\vp^{\cU}} (X) \xi = \lambda^{it} X \xi$ for all $t \in \bbR$, and $X \xi \neq 0$, so by the spectral theorem $X \xi$ is an eigenvector of $\Delta$ with eigenvalue $\lambda$.  Fact~\ref{fact:golodets} now gives (3).  The last assertion holds because $\cE(M)$ depends only on $\Th(M)$.
\end{proof}

In particular, the asymptotic ratio set of a separable type \IIIone factor, restricted to $(0,1)$, is determined by its elementary theory.  Moreover, membership of a given $\lambda \in (0,1)$ in this set is expressed by explicit $\forall\exists$-conditions.

Thus, relative to $\Tiii$, absorbing $\mathcal{R}_{\lambda}$ is axiomatized by the $\forall\exists$-conditions $\kappa_{\lambda,m} = 0$, in the sense that a separable \IIIone factor satisfies them if and only if it absorbs $\mathcal{R}_{\lambda}$ tensorially.  We show in Corollary~\ref{cor:univstrata} that no universal or existential axioms can do this.

Together with Theorem~\ref{thm:absorb}, the following two results compute $\cE$ for some basic examples.

\begin{proposition}\label{prop:powers}
    Let $N$ be a separable full type \IIIone factor and let $0 < \lambda < 1$.  Then $M_{\lambda} = N \vnt \mathcal{R}_{\lambda}$ is a separable \IIIone factor, and
    \[
        \lambda \in \cE(M_{\lambda}) \subseteq \{\lambda^{k} : k \geq 1\}.
    \]
\end{proposition}

\begin{proof}
    Since $N$ is of type $\mathrm{III}_{1}$, so is $M_{\lambda}$, because the tensor product of a type \IIIone factor with any factor is again of type $\mathrm{III}_{1}$.  Fix a faithful normal state $\rho$ on $N$.  We compute $\cE(M_{\lambda})$ with the state $\Phi = \rho \otimes \vp_{\lambda}$.  Since $(M_{\lambda} , \Phi) = (N, \rho) \vnt \bigotimes_{j \geq 1} (\Mat{2}, \omega_{\lambda})$, Lemma~\ref{lem:tail} gives $\lambda \in \cE(M_{\lambda})$.

    For the converse, let $\mu \in \cE(M_{\lambda})$ and let $\cU$ be a free ultrafilter on $\bbN$.  By Lemma~\ref{lem:eigenultra}, there is a nonzero $\mu$-eigenoperator $X$ of $\sigma^{\Phi^{\cU}}$ in $M_{\lambda}' \cap M_{\lambda}^{\cU}$.  By Fact~\ref{fact:HMV}, $X$ lies in $N' \cap M_{\lambda}^{\cU} = \mathcal{R}_{\lambda}^{\cU}$, so $X = (1 \otimes y_{s})^{\cU}$ for some $(y_{s})^{\cU} \in \mathcal{R}_{\lambda}^{\cU}$.  Let $T = 2 \pi/|\log \lambda|$.  Since $\sigma_{T}^{\vp_{\lambda}} = \mathrm{id}$, the automorphism $\sigma_{T}^{\Phi} = \sigma_{T}^{\rho} \otimes \sigma_{T}^{\vp_{\lambda}}$ fixes each $1 \otimes y_{s}$, so $\sigma_{T}^{\Phi^{\cU}} (X) = X$ by \cite[Theorem 4.1]{AH14}.  Hence $\mu^{iT} X = X$, and as $X \neq 0$, we get $\mu^{iT} = 1$, that is, $\log \mu/\log \lambda \in \bbZ$.  Since $\log \mu$ and $\log \lambda$ are negative, $\mu = \lambda^{k}$ for some $k \geq 1$.
\end{proof}

\begin{lemma}\label{lem:noeigen}
    Let $N$ be a separable full type \IIIone factor, and let $B$ be $\bbC$ or a separable \IIone factor.  Then $\cE(B \vnt N) = \emptyset$.
\end{lemma}

\begin{proof}
    Let $\rho$ be a faithful normal state on $N$, let $\tau$ be the trace of $B$, write $D = B \vnt N$ and $\Phi = \tau \otimes \rho$, let $\cU$ be a free ultrafilter on $\bbN$, and suppose that $\mu \in \cE(D)$.  By Lemma~\ref{lem:eigenultra}, there is a nonzero $\mu$-eigenoperator $X$ of $\sigma^{\Phi^{\cU}}$ in $D' \cap D^{\cU}$.  By Fact~\ref{fact:HMV}, applied with the tensor factors exchanged, $X$ lies in $N' \cap D^{\cU} = B^{\cU}$, so $X = (b_{s} \otimes 1)^{\cU}$ for some $(b_{s})^{\cU} \in B^{\cU}$.  As $\sigma_{t}^{\Phi} = \mathrm{id} \otimes \sigma_{t}^{\rho}$ fixes each $b_{s} \otimes 1$, \cite[Theorem 4.1]{AH14} gives $\sigma_{t}^{\Phi^{\cU}} (X) = X$ for all $t \in \bbR$.  For $t = \pi/|\log \mu|$ we have $\mu^{it} = -1$, so $X = -X$, contradicting $X \neq 0$.
\end{proof}

We use the isomorphism $\mathcal{R}_{\lambda} \vnt \mathcal{R}_{\mu} \cong \Rinf$ of Araki and Woods \cite{AW68}, valid whenever $\log \lambda/\log \mu$ is irrational, and the isomorphisms $\mathcal{R}_{\lambda} \vnt \mathcal{R}_{\lambda} \cong \mathcal{R}_{\lambda}$ and $\Rinf \vnt \Rinf \cong \Rinf$ obtained from these by regrouping tensor factors.

\begin{corollary}\label{cor:trichotomy}
    Let $M$ be a type \IIIone factor.  Then $\cE(M)$ is empty, or equal to $\{\nu^{k} : k \geq 1\}$ for some $\nu \in (0,1)$, or equal to $(0,1)$.  The last case occurs if and only if $\frac{1}{2}, \frac{1}{3} \in \cE(M)$.  It occurs whenever $M \cong M \vnt \Rinf$, and if $M$ is separable, it occurs only then.
\end{corollary}

\begin{proof}
    By downward L\"{o}wenheim–Skolem, for the first two assertions, we may assume that $M$ is separable.

    By Theorem~\ref{thm:absorb},
    \[
        \cE(M) = \cA(M) = r_{\infty} (M) \cap (0,1).
    \]
    By \cite[Lemma 6.5]{AW68}, $r_{\infty} (M) \setminus \{0\}$, if nonempty, is a multiplicative subgroup of $\bbR_{>0}$.  Since $\cE(M)$ is closed in $(0,1)$ by \eqref{eq:lipschitz}, it follows that $\cE(M)$ is empty, is of the form $\{\nu^{k} : k \geq 1\}$ for some $\nu \in (0,1)$, or is all of $(0,1)$.  Since $\log 2/\log 3$ is irrational, the last case occurs if and only if $1/2, 1/3 \in \cE(M)$.

    Now let $M$ be arbitrary.  If $M \cong M \vnt \Rinf$, then $M$ absorbs every Powers factor, so $\cE(M) = (0,1)$ by Theorem~\ref{thm:absorb}.  Conversely, if $M$ is separable and $\cE(M) = (0,1)$, then Theorem~\ref{thm:absorb} gives
    \[
        M \cong M \vnt \mathcal{R}_{1/2} \vnt \mathcal{R}_{1/3} \cong M \vnt \Rinf.
    \]
\end{proof}

Let $\TR$ be the union of $\Tiii$ with the conditions $\kappa_{\mu,m} = 0$ for $\mu \in \{\frac{1}{2}, \frac{1}{3}\}$ and $m \geq 1$.

\begin{corollary}\label{cor:rinfaxioms}
    $\TR$ is effectively enumerable, and its models are the \wstar-probability spaces $(M, \vp)$ with $M$ a type \IIIone factor and $\cE(M) = (0,1)$.  Every type \IIIone factor $M$ with $M \cong M \vnt \Rinf$ is a model of $\TR$, and a separable \IIIone factor is a model of $\TR$ if and only if it absorbs $\Rinf$ tensorially.
\end{corollary}

\begin{proof}
    The sentences $\kappa_{\mu,m}$ with $\mu \in \{\frac{1}{2}, \frac{1}{3}\}$ depend effectively on $m$, so $\TR$ is effectively enumerable by Theorem~\ref{thm:axioms}.  The remaining assertions follow from Theorem~\ref{thm:axioms}, Corollary~\ref{cor:trichotomy}, and the inclusion $\cA(M) \subseteq \cE(M)$ of Theorem~\ref{thm:absorb}.
\end{proof}

\section{Universal theories and computability}\label{sec:consequences}

In this section, we combine our effective axiomatizations of the previous section with the work of the author, Goldbring, and Hart \cite{AGH24} and with a theorem of Marrakchi \cite{Ma20} to obtain computable model-theoretic consequences.  A sentence is \emph{universal} if it has the form $\sup_{\bar{x}} \theta(\bar{x})$ with $\theta$ quantifier-free, and the \emph{universal theory} of $(M, \vp)$ is the map $\sigma \mapsto \sigma^{(M, \vp)}$ on universal sentences.  If $(M, \vp)$ embeds into an ultrapower of $(N, \psi)$, then $\sigma^{(M, \vp)} \leq \sigma^{(N, \psi)}$ for every universal sentence $\sigma$.  We say that $(M, \vp)$ has QWEP if $M$ does.

\begin{fact}[{\cite[Section 4]{AGH24}}]\label{fact:AGH}
    \begin{enumerate}
        \item A \wstar-probability space $(M, \vp)$ has QWEP if and only if $\sigma^{(M, \vp)} \leq \sigma^{\Rinf}$ for every universal sentence $\sigma$ (this follows from \cite{AHW16}).
        \item There is no effectively enumerable set $T$ of $\LW$-conditions such that $\Rinf \vDash T$ and every model of $T$ has QWEP.  In particular, the universal theory of $\Rinf$ is not computable.
    \end{enumerate}
\end{fact}

The second statement is \cite[Theorem 4.5 and the remark following it]{AGH24}, the failure of the $\Rinf$-embedding problem.  This is the analogue for $\mathcal{R}_\infty$ of the theorem of Goldbring and Hart that the universal theory of $\mathcal{R}$ is not computable~\cite{GH24}.  It is proved there in the language $\mathcal{L}_{\mathrm{W}^{*}}$ of \cite[Section 3]{AGH24}, whose sorts are the sets of totally $K$-bounded elements, as in $\LW$. The proof uses only that, on a tracial von Neumann algebra $(M, \tau)$, each sort $\TB{K}(M, \tau)$ is the operator norm ball of radius $K$, the modular automorphism group is trivial, and $\|x\|_{\tau}^{\#} = \|x\|_{\tau}$, so, because the extra symbols in \cite{AAGHS26} are given by quantifier-free terms on tracial von Neumann algebras, it applies verbatim in $\LW$.

\begin{lemma}\label{lem:Rinfmin}
    Let $M$ be a type \IIIone factor.  Then $\sigma^{\Rinf} \leq \sigma^{M}$ for every universal sentence $\sigma$, with equality for all universal $\sigma$ if and only if $M$ has QWEP.
\end{lemma}

\begin{proof}
    Suppose first that $M$ is separable.  By \cite[Theorem D(i)]{Ma20}, $M$ contains a copy of $\Rinf$ with a faithful normal conditional expectation $E$.  If $\psi$ is a faithful normal state on $\Rinf$, then $(\Rinf, \psi)$ embeds into $(M, \psi \circ E)$, so $\sigma^{\Rinf} \leq \sigma^{M}$ for every universal sentence $\sigma$.  In general, the downward L\"{o}wenheim–Skolem theorem \cite{BBHU08} gives a separable elementary substructure of $(M, \vp)$, which is a separable type \IIIone factor by Theorem~\ref{thm:axioms} and has the same universal theory as $M$.  The last statement follows from Fact~\ref{fact:AGH}(1).
\end{proof}

For a set $T$ of $\LW$-conditions and a sentence $\theta$, put $\theta^{T} = \sup\{\theta^{(M, \vp)} : (M, \vp) \vDash T\}$.  We say that $T$ is \emph{decidable} if $\theta \mapsto \theta^{T}$ is computable.  If $T$ is effectively enumerable, then by the completeness theorem \cite{BYP10} one can effectively enumerate the rationals $q > \theta^{T}$, uniformly in $\theta$, and a complete effectively enumerable theory is decidable.

\begin{lemma}\label{lem:nonqwep}
    Let $T$ be an effectively enumerable set of $\LW$-conditions that has a model.  If $\Tiii \subseteq T$, or if some model of $T$ is a type \IIIone factor with QWEP, then $T$ has a model without QWEP.
\end{lemma}

\begin{proof}
    In the second case, $T \cup \Tiii$ is effectively enumerable by Theorem~\ref{thm:axioms} and has a model, and its models are models of $T$, so it suffices to treat the first case.  Suppose that $\Tiii \subseteq T$ and that every model of $T$ has QWEP.  By Lemma~\ref{lem:Rinfmin}, every model of $T$ then has the universal theory of $\Rinf$, so $\sigma^{T} = \sigma^{\Rinf} = -(-\sigma)^{T}$ for every universal sentence $\sigma$.  Enumerating the rationals above $\sigma^{T}$ and above $(-\sigma)^{T}$ then computes $\sigma^{\Rinf}$ uniformly in $\sigma$, contradicting Fact~\ref{fact:AGH}(2).
\end{proof}

Applied to sets of conditions satisfied by $\Rinf$, Lemma~\ref{lem:nonqwep} recovers the first assertion of Fact~\ref{fact:AGH}(2).  It also applies to sets of conditions that $\Rinf$ does not satisfy, such as those whose models are all full.  Full type \IIIone factors with QWEP exist.

\begin{lemma}\label{lem:fullqwep}
    There exists a separable full \IIIone factor with QWEP.
\end{lemma}

\begin{proof}
    Let $N$ be the free Araki–Woods factor associated with the orthogonal representation on $\bbR^{4}$ given by the direct sum of rotations with angular frequencies $\log 2$ and $\log 3$.  By \cite[Theorem 6.1]{Shl97}, $N$ is a full type \IIIone factor, and by \cite{Nou06}, it has QWEP.
\end{proof}

By Lemmas~\ref{lem:nonqwep} and~\ref{lem:fullqwep}, no effectively enumerable set of $\LW$-conditions has as its models exactly the type \IIIone factors with QWEP, or exactly the full, or exactly the non-full, type \IIIone factors with QWEP.

We apply the low basis theorem as follows.  Let $T$ be an effectively enumerable set of $\LW$-conditions that has a model.  Fix a computable list $(\theta_{l})_{l \geq 1}$ of sentences in which every sentence occurs infinitely often, together with computable bounds $C_{l}$ for the values of $\theta_{l}$.  Consider the tree of finite sequences $(r_{1} , \ldots, r_{s})$ with $r_{l} \in 2^{-l} \bbZ \cap [-C_{l} - 1, C_{l} + 1]$ for which $T \cup \{|\theta_{l} - r_{l}| \dminus 2^{-l} = 0 : l \leq s\}$ has a model.  It is computably bounded, and by the completeness theorem \cite{BYP10} the set of finite sequences outside it is effectively enumerable, so its infinite paths form a nonempty $\Pi_{1}^{0}$ class.  Each path $r$ determines a completion $t_{r}$ of $T$ that is computable from $r$.  By the low basis theorem \cite{JS72} there is a low path $r$, so $t_{r}$ is low, and by \cite{Cam23} $t_{r}$ is the theory of a structure admitting a presentation of low Turing degree.  We refer to this as the \emph{low basis argument}.

\begin{theorem}\label{thm:approx}
    Let $T \supseteq \Tw$ be an effectively enumerable set of $\LW$-conditions, and suppose that some model $(F, \psi)$ of $T$ is a type \IIIone factor with QWEP.  Then there are separable models $(M_{n} , \vp_{n})$ of $T$ without QWEP such that:
    \begin{enumerate}
        \item $\theta^{(M_{n} , \vp_{n})} \to \theta^{(F, \psi)}$ for every sentence $\theta$;
        \item $(M_{n} , \vp_{n})$ does not embed into any ultrapower of $(M_{m} , \vp_{m})$ whenever $n < m$, so the $(M_{n} , \vp_{n})$ have pairwise distinct universal theories;
        \item every free ultraproduct $\prod_{\cU} (M_{n} , \vp_{n})$ is elementarily equivalent to $(F, \psi)$, and in particular has QWEP;
        \item each $(M_{n} , \vp_{n})$ has a low theory and admits a presentation of low Turing degree.
    \end{enumerate}
\end{theorem}

\begin{proof}
    Fix an enumeration $(\theta_{j})_{j \geq 1}$ of all sentences.  For $n \geq 1$ and $j \leq n$, choose rationals $a_{n,j} < \theta_{j}^{(F, \psi)} < b_{n,j}$ with $b_{n,j} - a_{n,j} < 1/n$, and let
    \[
        T_{n} = T \cup \{a_{n,j} \dminus \theta_{j} = 0, \ \theta_{j} \dminus b_{n,j} = 0 : j \leq n\}.
    \]
    Then $T_{n}$ is effectively enumerable and $(F, \psi) \vDash T_{n}$, so $T_{n}$ has a model without QWEP by Lemma~\ref{lem:nonqwep}.  By Fact~\ref{fact:AGH}(1), the universal theory of this model exceeds that of $\Rinf$ at some universal sentence $\rho_{n}$, and we choose a rational $q_{n}$ strictly between the two values, so that $\rho_{n}^{\Rinf} < q_{n}$.  The set $T_{n} \cup \{q_{n} \dminus \rho_{n} = 0\}$ is effectively enumerable and has a model, so the low basis argument gives a separable model $(N_{n} , \psi_{n})$ of it with low theory that admits a presentation of low Turing degree.  It does not have QWEP by Fact~\ref{fact:AGH}(1), since $\rho_{n}^{(N_{n} , \psi_{n})} \geq q_{n} > \rho_{n}^{\Rinf}$.

    Since $|\theta_{j}^{(N_{n} , \psi_{n})} - \theta_{j}^{(F, \psi)}| < 1/n$ for $j \leq n$, we have $\theta^{(N_{n} , \psi_{n})} \to \theta^{(F, \psi)}$ for every sentence $\theta$.  By Lemma~\ref{lem:Rinfmin}, $\rho_{k}^{(F, \psi)} = \rho_{k}^{\Rinf} < q_{k}$, so for each $k$ we have $\rho_{k}^{(N_{n} , \psi_{n})} < q_{k}$ for all large $n$.  Choose $k_{1} < k_{2} < \cdots$ recursively so that $\rho_{k_{i}}^{(N_{k_{l}} , \psi_{k_{l}})} < q_{k_{i}}$ whenever $i < l$; at each stage these are finitely many conditions, all of which hold for every large index.  Put $(M_{n} , \vp_{n}) = (N_{k_{n}} , \psi_{k_{n}})$.  Then (1) and (4) hold.  For $n < m$ we have $\rho_{k_{n}}^{(M_{n} , \vp_{n})} \geq q_{k_{n}} > \rho_{k_{n}}^{(M_{m} , \vp_{m})}$, so $(M_{n} , \vp_{n})$ does not embed into an ultrapower of $(M_{m} , \vp_{m})$, which proves (2).  Finally, (3) follows from (1) and \L{}o\'{s}’s theorem, and the ultraproduct has QWEP by Fact~\ref{fact:AGH}(1), since it has the universal theory of $(F, \psi)$, which is that of $\Rinf$ by Lemma~\ref{lem:Rinfmin}.
\end{proof}

\begin{corollary}\label{cor:qwep}
    Let $F$ be a type \IIIone factor with QWEP, for instance $\Rinf$ or the factor of Lemma~\ref{lem:fullqwep}, and let $\psi$ be a faithful normal state on $F$.  Then the models $(M_{n} , \vp_{n})$ of Theorem~\ref{thm:approx} can be chosen so that each $M_{n}$ is a type \IIIone factor, which is full if $F$ is full and non-full if $F$ is not full.  Consequently:
    \begin{enumerate}
        \item there are infinitely many distinct universal theories of full type \IIIone factors, and also of non-full type \IIIone factors;
        \item none of the classes of type \IIIone factors without QWEP, of full type \IIIone factors without QWEP, and of non-full type \IIIone factors without QWEP is axiomatizable.
    \end{enumerate}
\end{corollary}

\begin{proof}
    If $F$ is not full, apply Theorem~\ref{thm:approx} to $T = \Tiii \cup \{\delta_{m} = 0 : m \geq 1\}$, which is effectively enumerable by Theorem~\ref{thm:nonfull} and satisfied by $(F, \psi)$ by Theorem~\ref{thm:nonfull}.  If $F$ is full, apply it to $T = \Tiii$.  By Theorem~\ref{thm:nonfull} there is $m \geq 1$ with $\delta_{m}^{(F, \psi)} > 0$, so $\delta_{m}^{(M_{k} , \vp_{k})} > 0$ for all large $k$ by Theorem~\ref{thm:approx}(1), and after discarding finitely many terms every $M_{k}$ is full by Theorem~\ref{thm:nonfull}.  Now (1) follows from Theorem~\ref{thm:approx}(2), applied to $\Rinf$ and to the factor of Lemma~\ref{lem:fullqwep}.  For (2), the free ultraproducts of the sequence are elementarily equivalent to $(F, \psi)$, so they have QWEP, and by Theorem~\ref{thm:nonfull} they are full exactly when $F$ is.  So none of the three classes is closed under ultraproducts.
\end{proof}

\begin{corollary}\label{cor:decidable}
    \begin{enumerate}
        \item The theory of type \IIIone factors is effectively enumerable but not decidable, and the same holds for the theory of non-full type \IIIone factors.
        \item No type \IIIone factor with QWEP has a decidable theory.  In particular, the theory of such a factor is not effectively enumerable.
        \item More generally, let $\mathcal{C}$ be a class of type \IIIone factors that contains a factor with QWEP, and put $\theta^{\mathcal{C}} = \sup\{\theta^{M} : M \in \mathcal{C}\}$ for every sentence $\theta$.  Then the common theory $\theta \mapsto \theta^{\mathcal{C}}$ of $\mathcal{C}$ is not computable.  This applies, for instance, to the class of full type \IIIone factors.
    \end{enumerate}
\end{corollary}

\begin{proof}
    (1) Let $T$ be $\Tiii$ or $\Tiii \cup \{\delta_{m} = 0 : m \geq 1\}$, which are effectively enumerable by Theorem~\ref{thm:axioms} and Theorem~\ref{thm:nonfull}.  Every model of $T$ is a type \IIIone factor and $\Rinf \vDash T$, so Lemma~\ref{lem:Rinfmin} gives $\inf\{\sigma^{(M, \vp)} : (M, \vp) \vDash T\} = \sigma^{\Rinf}$ for every universal sentence $\sigma$.  The left side equals $-(-\sigma)^{T}$, so if $T$ were decidable, the universal theory of $\Rinf$ would be computable, contradicting Fact~\ref{fact:AGH}(2).

    (2) If $M$ has QWEP, then $M$ has the universal theory of $\Rinf$ by Lemma~\ref{lem:Rinfmin}, and this universal theory is not computable by Fact~\ref{fact:AGH}(2).  So $\Th(M)$ is not decidable, and hence not effectively enumerable.

    (3) By Lemma~\ref{lem:Rinfmin}, $\inf\{\sigma^{M} : M \in \mathcal{C}\} = \sigma^{\Rinf}$ for every universal sentence $\sigma$, the infimum being attained at a factor in $\mathcal{C}$ with QWEP.  The left side equals $-(-\sigma)^{\mathcal{C}}$, so we conclude as in~(1).  The factor of Lemma~\ref{lem:fullqwep} is full and has QWEP.
\end{proof}

Write $\mathcal{X}$ for the set of complete theories $\Th(M)$ of type \IIIone factors $M$, equipped with the logic topology, for which the sets $\{t \in \mathcal{X} : \theta_{1}^{t} < c_{1} , \ldots, \theta_{k}^{t} < c_{k}\}$, with $\theta_{j}$ sentences and $c_{j}$ real numbers, form a basis; here $\theta^{t}$ is the value of $\theta$ in any model of $t$.  By Theorem~\ref{thm:nonfull}, the theories of full type \IIIone factors form an open subset of $\mathcal{X}$, and those of non-full type \IIIone factors form a closed subset.  By Fact~\ref{fact:AGH}(1) and Lemma~\ref{lem:Rinfmin}, a type \IIIone factor has QWEP if and only if it has the universal theory of $\Rinf$.  So having QWEP depends only on the theory, and the theories of type \IIIone factors with QWEP form the closed set $\{t \in \mathcal{X} : \sigma^{t} \leq \sigma^{\Rinf} \text{ for every universal } \sigma\}$.

\begin{theorem}\label{thm:general}
    Let $T \supseteq \Tiii$ be an effectively enumerable set of $\LW$-conditions, let $\mathcal{X}_{T} \subseteq \mathcal{X}$ be the set of theories of models of $T$, let $W \subseteq \mathcal{X}$ be open, and put $\mathcal{Z} = \mathcal{X}_{T} \cap W$.
    \begin{enumerate}
        \item The low theories in $\mathcal{Z}$ of separable \IIIone factors without QWEP that admit a presentation of low Turing degree form a dense subset of $\mathcal{Z}$.
        \item The theories in $\mathcal{Z}$ of type \IIIone factors with QWEP form a relatively closed nowhere dense subset of $\mathcal{Z}$.
        \item Every $t \in \mathcal{Z}$ of a factor with QWEP is the limit of the theories of models $(M_{n} , \vp_{n})$ of $T$ as in Theorem~\ref{thm:approx}, with $\Th(M_{n}) \in \mathcal{Z}$ for every $n$.
    \end{enumerate}
\end{theorem}

\begin{proof}
    (1) Let $U \subseteq \mathcal{X}$ be open with $U \cap \mathcal{Z} \neq \emptyset$, and let $t_{0} \in U \cap \mathcal{Z}$.  Choose sentences $\theta_{1} , \ldots, \theta_{k}$, real numbers $c_{j}$, and rationals $c'_{j}$ with $\theta_{j}^{t_{0}} < c'_{j} < c_{j}$ for all $j$ and $\{t \in \mathcal{X} : \theta_{j}^{t} < c_{j} \text{ for all } j\} \subseteq U \cap W$.  Let $T' = T \cup \{\theta_{j} \dminus c'_{j} = 0 : 1 \leq j \leq k\}$.  Then $T'$ is effectively enumerable, every model of $t_{0}$ is a model of $T'$, and the theory of every model of $T'$ lies in $U \cap \mathcal{Z}$.  By Lemma~\ref{lem:nonqwep}, $T'$ has a model $(M, \vp)$ without QWEP, and by Fact~\ref{fact:AGH}(1) there are a universal sentence $\sigma$ and a rational $q$ with $\sigma^{\Rinf} < q < \sigma^{(M, \vp)}$.  The set $T' \cup \{q \dminus \sigma = 0\}$ is effectively enumerable and is satisfied by $(M, \vp)$, and none of its models has QWEP by Fact~\ref{fact:AGH}(1).  The low basis argument applied to this set gives a separable type \IIIone factor without QWEP, whose theory is low and lies in $U \cap \mathcal{Z}$, and which admits a presentation of low Turing degree.

    (2) The theories with QWEP form a closed subset of $\mathcal{X}$, and by~(1) their complement in $\mathcal{Z}$ is dense in $\mathcal{Z}$.

    (3) Apply Theorem~\ref{thm:approx} to $T$ and a model of $t$.  The theories of the resulting factors $M_{n}$ lie in $\mathcal{X}_{T}$ and converge to $t \in W$, so they lie in $W$ for all large $n$, and we discard the remaining terms.
\end{proof}

\begin{corollary}\label{cor:dense}
    \begin{enumerate}
        \item The theories of type \IIIone factors with QWEP form a closed nowhere dense subset of $\mathcal{X}$.
        \item The low theories of separable type \IIIone factors without QWEP that admit a presentation of low Turing degree form a dense subset of $\mathcal{X}$.  Those of non-full such factors form a dense subset of the set of theories of non-full type \IIIone factors.
    \end{enumerate}
\end{corollary}

\begin{proof}
    Apply Theorem~\ref{thm:general} with $W = \mathcal{X}$ and $T = \Tiii$, or $T = \Tiii \cup \{\delta_{m} = 0 : m \geq 1\}$, which is effectively enumerable by Theorem~\ref{thm:nonfull}.
\end{proof}

\begin{question}
    Is there a type \IIIone factor with a decidable theory?  By Corollary~\ref{cor:decidable}(2), such a factor cannot have QWEP.
\end{question}

\subsection{Absorption of Powers factors}\label{subsec:absorption}

For $t \in \mathcal{X}$ we write $\cE(t)$ for $\cE(M)$, where $M$ is any type \IIIone factor with $\Th(M) = t$; this is well defined since $\cE(M)$ depends only on $\Th(M)$.

\begin{remark}\label{rem:absorption}
    For a set $S \subseteq (0,1)$ of one of the three forms in Corollary~\ref{cor:trichotomy}, let $\mathcal{X}_{S} = \{t \in \mathcal{X} : \cE(t) = S\}$.  By Corollary~\ref{cor:trichotomy}, $\mathcal{X}$ is the disjoint union of $\mathcal{X}_{\emptyset}$, of the sets $\mathcal{X}_{\nu} = \mathcal{X}_{\{\nu^{k} : k \geq 1\}}$ for $0 < \nu < 1$, and of $\mathcal{X}_{(0,1)}$.  For every $\mu$, the set $\{t \in \mathcal{X} : \mu \in \cE(t)\}$ is closed, as it is defined by the conditions $\kappa_{\mu,m} = 0$, so $\mathcal{X}_{(0,1)}$ is closed.  By Theorem~\ref{thm:absorb} and Corollary~\ref{cor:trichotomy}, a separable type \IIIone factor $M$ has its theory in $\mathcal{X}_{\emptyset}$ if and only if it absorbs no Powers factor tensorially, in $\mathcal{X}_{\nu}$ if and only if $\cA(M) = \{\nu^{k} : k \geq 1\}$, and in $\mathcal{X}_{(0,1)}$ if and only if $M \cong M \vnt \Rinf$.

    If $N$ is a separable full \IIIone factor and $0 < \nu < 1$, then $\cE(N \vnt \mathcal{R}_{\nu}) = \{\nu^{k} : k \geq 1\}$ by Proposition~\ref{prop:powers} and Corollary~\ref{cor:trichotomy}, so $\Th(N \vnt \mathcal{R}_{\nu}) \in \mathcal{X}_{\nu}$.  In particular, $\mathcal{X}_{\nu}$ is nonempty for every $0 < \nu < 1$.  We show in Section~\ref{sec:continuum} that $\mathcal{X}_{\emptyset}$ has cardinality $2^{\aleph_0}$.
\end{remark}

\begin{proposition}\label{prop:itpfi}
    Let $M$ be a type \IIIone factor, and let $(P, \psi) = \bigotimes_{j \geq 1} (A_{j} , \psi_{j})$ be an infinite tensor product of finite-dimensional factors $A_{j}$ with faithful states $\psi_{j}$.  Then $\Thu(M \vnt P) = \Thu(M)$.  In particular, this holds for $P = \mathcal{R}$, for $P = \mathcal{R}_{\lambda}$ with $0 < \lambda < 1$, and for $P = \Rinf$.
\end{proposition}

\begin{proof}
    Fix a faithful normal state $\vp$ on $M$ and put $\theta = \vp \otimes \psi$.  For $n \geq 1$, let
    \[
        Q_{n} = M \vnt \bigotimes_{j = 1}^{n} A_{j} \subseteq M \vnt P.
    \]
    The $\theta$-preserving conditional expectations $E_{n}$ onto $Q_{n}$ preserve the sorts by \eqref{eq:expectation}, and $E_{n} (x) \to x$ in $\|\cdot\|_{\theta}^{\#}$ for every $x \in M \vnt P$ by the martingale convergence theorem.

    Thus $(M \vnt P, \theta)$ is the completion of the increasing union of the $\LW$-structures $(Q_{n} , \theta|_{Q_{n}})$.  Hence, for every universal sentence $\sigma$,
    \[
        \sigma^{(M \vnt P, \theta)} = \sup_{n} \sigma^{(Q_{n} , \theta|_{Q_{n}})}.
    \]
    Since $M$ is properly infinite, each $Q_{n}$ is isomorphic to $M$.  Therefore the right-hand side equals $\sigma^{M} = \sigma^{(M, \vp)}$.
\end{proof}

\begin{corollary}\label{cor:univstrata}
    \begin{enumerate}
        \item For every type \IIIone factor $M$, the factor $M \vnt \Rinf$ absorbs $\Rinf$ tensorially and has the universal theory of $M$.  So every universal theory of a type \IIIone factor is the universal theory of a factor whose theory lies in $\mathcal{X}_{(0,1)}$.
        \item Let $N_{0}$ be a separable full type \IIIone factor and let $0 < \nu < 1$.  Then $N_{0}$, $\mathcal{R} \vnt N_{0}$, $N_{0} \vnt \mathcal{R}_{\nu}$, and $N_{0} \vnt \Rinf$ have the same universal theory and the same existential theory.  The first is full, and the theories of the other three lie in $\mathcal{X}_{\emptyset}$, $\mathcal{X}_{\nu}$, and $\mathcal{X}_{(0,1)}$, respectively.
        \item Each of the sets $\mathcal{X}_{\emptyset}$, $\mathcal{X}_{\nu}$ for $0 < \nu < 1$, and $\mathcal{X}_{(0,1)}$ contains the theory of a factor with QWEP, and contains theories of separable factors without QWEP having infinitely many distinct universal theories.
        \item Let $\mathcal{C}$ be the class of non-full type \IIIone factors, or the class of type \IIIone factors $M$ with $\lambda \in \cE(M)$ for a fixed $0 < \lambda < 1$, or the class of type \IIIone factors $M$ with $\cE(M) = (0,1)$.  Then there is no set $\Sigma$ of conditions $\sigma = 0$ with every $\sigma$ universal, or with every $\sigma$ existential, such that the models of $\Tiii \cup \Sigma$ are exactly the \wstar-probability spaces $(M, \vp)$ with $M \in \mathcal{C}$.
    \end{enumerate}
\end{corollary}

\begin{proof}
    (1) We have $(M \vnt \Rinf) \vnt \Rinf \cong M \vnt \Rinf$, and $\Thu(M \vnt \Rinf) = \Thu(M)$ by Proposition~\ref{prop:itpfi}.  The last assertion follows from Corollary~\ref{cor:trichotomy}.

    (2) The universal theories agree by Proposition~\ref{prop:itpfi}, and hence so do the existential theories, since $\inf_{\bar{x}} \eta = -\sup_{\bar{x}} (-\eta)$.  Moreover, $\cE(\mathcal{R} \vnt N_{0}) = \emptyset$ by Lemma~\ref{lem:noeigen}, $\Th(N_{0} \vnt \mathcal{R}_{\nu}) \in \mathcal{X}_{\nu}$ by Remark~\ref{rem:absorption}, and $\Th(N_{0} \vnt \Rinf) \in \mathcal{X}_{(0,1)}$ by~(1).

    (3) Apply~(2) with $N_{0}$ the factor of Lemma~\ref{lem:fullqwep}, which has QWEP and hence the universal theory of $\Rinf$ by Lemma~\ref{lem:Rinfmin}, so that all four factors have QWEP by Fact~\ref{fact:AGH}(1).  By Corollary~\ref{cor:qwep} and Theorem~\ref{thm:approx}, there are separable full type \IIIone factors $N_{k}$, $k \geq 1$ without QWEP, and with pairwise distinct universal theories.  Applying~(2) to each $N_{k}$ gives the second assertion, as the factors produced have the universal theory of $N_{k}$ and so do not have QWEP, by Fact~\ref{fact:AGH}(1).

    (4) Let $N_{0}$ be a separable full type \IIIone factor.  Then $N_{0} \notin \mathcal{C}$: it is full, and $\cE(N_{0}) = \emptyset$ by Lemma~\ref{lem:noeigen} with $B = \bbC$.  On the other hand, $\mathcal{R} \vnt N_{0}$ is not full since $\mathcal{R}$ is not, $\lambda \in \cE(N_{0} \vnt \mathcal{R}_{\lambda})$ by Lemma~\ref{lem:tail}, and $\cE(N_{0} \vnt \Rinf) = (0,1)$ by~(1).  If $\Sigma$ were such a set, the relevant one of these three factors would satisfy $\Sigma$, hence so would $N_{0}$ by~(2), and $N_{0}$ would be in $\mathcal{C}$.
\end{proof}

In particular, the $\forall\exists$ form of the sentences $\delta_m$ and $\kappa_{\lambda,m}$ is optimal.  Moreover, by Corollary~\ref{cor:univstrata}(3) and Corollary~\ref{cor:decidable}(3), the common theory of each of $\mathcal{X}_{\emptyset}$, $\mathcal{X}_{\nu}$ for $0 < \nu < 1$, and $\mathcal{X}_{(0,1)}$ is undecidable.

We regard a complete theory $t$ as an oracle through the function $\theta \mapsto \theta^{t}$, given by rational approximations; this is the sense in which the completions in the low basis argument are computable from paths.

The theory of a factor in $\mathcal{X}_{\lambda}$ always computes $\lambda$.

\begin{proposition}\label{prop:degree}
    Let $0 < \lambda < 1$ and $t \in \mathcal{X}_{\lambda}$.  Then $\lambda$ is computable from $t$.
\end{proposition}

\begin{proof}
    By \eqref{eq:lipschitz}, $\cE(t)$ is effectively closed in $(0,1)$ relative to $t$.  Choose rationals $a, b$ with $\lambda^{2} < a < \lambda < b < 1$.  Then
    \[
        \cE(t) \cap [a, b] = \{\lambda\}.
    \]
    Since an effectively closed singleton in a computably compact space is computable \cite[Fact 3.25]{DM23}, relativizing this fact to $t$ gives $\lambda \leq_{T} t$.
\end{proof}

The choice of $a$ and $b$ depends on $\lambda$, so the reduction is not necessarily uniform in $\lambda$.

\begin{corollary}\label{cor:degree}
    Let $0 < \lambda < 1$.
    \begin{enumerate}
        \item If $\lambda$ is not computable, then no theory in $\mathcal{X}_{\lambda}$ is decidable.  If $\lambda$ is not low, then no theory in $\mathcal{X}_{\lambda}$ is low.
        \item For every Turing degree $\mathbf{d}$ there is $\nu \in (0,1)$ such that $\mathcal{X}_{\nu}$ is nonempty and every theory in $\mathcal{X}_{\nu}$ computes a set of degree $\mathbf{d}$.
    \end{enumerate}
\end{corollary}

\begin{proof}
    (1) A complete theory is decidable exactly when it is computable.  If $t \in \mathcal{X}_{\lambda}$, then $\lambda \leq_{T} t$ by Proposition~\ref{prop:degree}, so $\lambda$ is computable if $t$ is, and $\lambda' \leq_{T} t' \leq_{T} \emptyset'$ if $t$ is low.

    (2) Choose $\nu \in (0,1)$ of degree $\mathbf{d}$, and let $N$ be the factor of Lemma~\ref{lem:fullqwep}.  Then $\Th(N \vnt \mathcal{R}_{\nu}) \in \mathcal{X}_{\nu}$ by Remark~\ref{rem:absorption}, and every theory in $\mathcal{X}_{\nu}$ computes $\nu$ by Proposition~\ref{prop:degree}.
\end{proof}

\begin{remark}\label{rem:ec}
    Goldbring and Houdayer showed that every separable existentially closed \wstar-probability space $(M, \vp)$ is a type \IIIone factor with $M \cong M \vnt \Rinf$ \cite[Theorem 3.9]{GH22}.  Their proof embeds $(\mathcal{R}_{\lambda} , \vp_{\lambda})$ into $M' \cap M^{\cU}$ using existential closedness and then applies \cite[Theorem 4.32]{AH14}, much as in the proof of Theorem~\ref{thm:absorb}.  By a version of their argument, the theories of existentially closed \wstar-probability spaces lie in $\mathcal{X}_{(0,1)}$.
\end{remark}

\section{Continuum many theories}\label{sec:continuum}

In this section $\bbN = \{1, 2, \ldots\}$.  Fix a separable full factor $N$ of type \IIIone and a faithful normal state $\rho$ on $N$, for example among the free Araki–Woods factors \cite{Shl97}, or the factor of Lemma~\ref{lem:fullqwep}.

Let $\Gamma$ be a countable group, let $\Gamma_{i}$ ($i \geq 1$) be copies of $\Gamma$, let $\Lambda_{i}$ ($i \geq 1$) be copies of $\bbZ$, put $\widetilde{\Gamma} = \bigoplus_{i \geq 1} \Gamma_{i}$, and let $\Sym$ be the group of finitary permutations of $\bbN$, acting on $\widetilde{\Gamma}$ by permuting the copies.  Following McDuff \cite[Section 2]{McD69}, as presented in \cite[Section 1.1]{BCI17}, $T_{0} (\Gamma)$ is the group generated by $\widetilde{\Gamma}$ and the $\Lambda_{j}$ with the only relations that $\Gamma_{i}$ and $\Lambda_{j}$ commute for $i \geq j \geq 1$, and $T_{1} (\Gamma)$ is defined in the same way with $\widetilde{\Gamma} \rtimes \Sym$ in place of $\widetilde{\Gamma}$.  The identification $\Gamma = \Gamma_{1}$ embeds $\Gamma$ in $T_{\varepsilon} (\Gamma)$, and inclusions of groups induce inclusions of the groups $T_{\varepsilon} (\Gamma)$.  For an infinite sequence $\alpha = (\alpha_{n})_{n \geq 1}$ in $\{0, 1\}^{\bbN}$, $T_{\alpha} (\Gamma)$ is the inductive limit of the increasing sequence of groups $T_{\alpha_{1}} \circ \cdots \circ T_{\alpha_{n}} (\Gamma)$ \cite[Definition 1.1]{BCI17}.  We put
\[
    B_{\alpha} = L(T_{\alpha} (\mathbb{F}_{2})),
\]
with trace $\tau_{\alpha}$, and write $\pre{\alpha} = (1, \alpha_{1} , \alpha_{2} , \ldots)$.  Set $D_{\alpha} = B_{\alpha} \vnt N$.  Each $D_{\alpha}$ is a separable type \IIIone factor.

Recall from Definition~\ref{def:eigen} the set $\cE(M) \subseteq (0,1)$, which depends only on $\Th(M)$.

\begin{maintheorem}\label{thm:continuum}
    \begin{enumerate}
        \item The algebras $N \vnt \mathcal{R}_{\lambda}$, for $0 < \lambda < 1$, are separable type \IIIone factors with pairwise distinct complete theories in $\LW$.  Indeed, $\lambda$ is the largest element of $\cE(N \vnt \mathcal{R}_{\lambda})$.
        \item The type \IIIone factors $D_{\pre{\alpha}}$, for $\alpha \in \{0, 1\}^{\bbN}$, have pairwise distinct complete theories in $\LW$.  Moreover, $\cE(D_{\pre{\alpha}}) = \emptyset$ for every $\alpha$, and all of these factors have the universal theory of $N$.
    \end{enumerate}
    Consequently, there are $2^{\aleph_{0}}$ complete theories of type \IIIone factors, and there are $2^{\aleph_{0}}$ complete theories of type \IIIone factors $M$ with $\cE(M) = \emptyset$, all with the same universal theory.
\end{maintheorem}

Part~(1) answers \cite[Question 4.9]{GH22}.  By Theorem~\ref{thm:absorb}, for a separable \IIIone factor $M$, $\cE(M)$ is the set of $\lambda$ with $M \cong M \vnt \mathcal{R}_{\lambda}$.  So the factors in~(1) are distinguished by which Powers factors they absorb tensorially, and~(2) shows that continuum many theories remain among factors that absorb no Powers factor, even up to elementary equivalence.  We discuss this further in Remark~\ref{rem:continuumstrata}.

\subsection{The invariants of Boutonnet, Chifan, and Ioana}

The following definitions are stated in \cite{BCI17} for arbitrary von Neumann algebras.

\begin{definition}[{\cite[Definition 3.1]{BCI17}}]\label{def:residual}
    A decreasing net $(A_{i})_{i \in I}$ of von Neumann subalgebras of a von Neumann algebra $M$, indexed by a directed set $I$, is \emph{residual} if
    \begin{enumerate}
        \item for every separable von Neumann subalgebra $Q \subseteq M$ there exists $i$ with $A_{i} \subseteq Q' \cap M$, and
        \item for every $i$ there exists a separable von Neumann subalgebra $Q \subseteq M$ with $Q' \cap M \subseteq A_{i}$.
    \end{enumerate}
\end{definition}

\begin{definition}[{\cite[Definitions 3.4, 3.7, and 4.1]{BCI17}}]\label{def:depth}
    Let $\cP$ be a property of von Neumann algebras.  A von Neumann algebra $M$ has $\cP$ \emph{at depth $1$} if $M$ has a residual net $(A_{i})_{i \in I}$ such that for every $i_{1}$ there is $i_{2} > i_{1}$ such that for every $i_{3} > i_{2}$ there is $i_{4} > i_{3}$ for which the inclusion
    \begin{equation}\label{eq:intervals}
        A'_{i_{3}} \cap A_{i_{2}} \subseteq A'_{i_{4}} \cap A_{i_{1}}
    \end{equation}
    admits an intermediate von Neumann algebra with $\cP$.  We put $\cP^{(0)} = \cP$, and $M$ has $\cP^{(k+1)}$ if it has $\cP^{(k)}$ at depth $1$.  A nonseparable von Neumann algebra $M$ has \emph{property $\Vt$} if there is a separable subalgebra $Q_{0} \subseteq M$ such that for all separable subalgebras $Q_{1} \subseteq Q'_{0} \cap M$ and $Q_{2} \subseteq M$ there is $u \in U(M)$ with $u Q_{1} u^{*} \subseteq Q'_{2} \cap M$.
\end{definition}

The proof of \cite[Lemma 3.5]{BCI17} uses only Definition~\ref{def:residual}, so whether $M$ has $\cP$ at depth $1$ does not depend on the choice of residual net.  Each property $\Vt^{(k)}$ is invariant under isomorphism of von Neumann algebras.

\begin{fact}[{\cite[Theorem 4.2]{BCI17}}]\label{fact:BCI}
    For every $\alpha \in \{0, 1\}^{\bbN}$, every $k \geq 1$, and every countably incomplete ultrafilter $\cU$, the tracial ultrapower $B_{\alpha}^{\cU}$ has $\Vt^{(k-1)}$ if and only if $\alpha_{k} = 1$.
\end{fact}

We use Fact~\ref{fact:HMV}, recalled in Section~\ref{sec:prelim}, with the tensor factors exchanged.

\subsection{Residual nets after tensoring}\label{subsec:residual}

Fix $\alpha \in \{0, 1\}^{\bbN}$ and write $B = B_{\alpha}$, $\tau = \tau_{\alpha}$, $D = B \vnt N$, and $\Phi = \tau \otimes \rho$.  Since $T_{\alpha_{1}}$ commutes with increasing unions, $T_{\alpha} (\mathbb{F}_{2}) = T_{\alpha_{1}} (\Gamma)$ for $\Gamma = T_{(\alpha_{2} , \alpha_{3} , \ldots)} (\mathbb{F}_{2})$, so $B = L(T_{\alpha_{1}} (\Gamma))$, and we use the notation of the construction above for this $\Gamma$.  Following \cite[Lemma 3.3]{BCI17}, let
\[
    P_{n} = L\Bigl(\bigoplus_{j \geq n} \Gamma_{j}\Bigr) \subseteq B \qquad (n \geq 1).
\]
Order $\bbN^{S}$ by $(n_{s}) < (m_{s})$ if $n_{s} < m_{s}$ for every $s \in S$.  For $\bfn = (n_{s})_{s \in S}$ in $\bbN^{S}$, set
\begin{equation}\label{eq:tails}
    A_{\bfn} = \prod_{s \to \cU} (P_{n_{s}} , \tau) \subseteq B^{\cU} \subseteq D^{\cU} ,
\end{equation}
the tracial ultraproduct of the indicated subalgebras, viewed inside $B^{\cU}$.  By \cite[Lemma 3.3]{BCI17}, $(A_{\bfn})_{\bfn}$ is a residual net in $B^{\cU}$.

\begin{lemma}\label{lem:residual}
    The net $(A_{\bfn})_{\bfn}$ is a residual net in $D^{\cU}$.
\end{lemma}

\begin{proof}
    We first verify condition~(1) of Definition~\ref{def:residual}.  By the proof of \cite[Corollary 2.5]{BCI17}, $\bigcup_{n} (P'_{n} \cap B)$ is weakly dense in $B$.  Consequently,
    \[
        \bigcup_{n} \bigl((P'_{n} \cap B) \vnt N\bigr)
    \]
    is strongly dense in $D$.  Since the unit ball of $P_{n} \otimes 1$ acts contractively from both sides in $\|\cdot\|_{\Phi}^{\#}$, the diagonal argument of \cite[Corollary 2.4]{BCI17} applies with $\|\cdot\|_{\Phi}^{\#}$ in place of $\|\cdot\|_{2}$.  Thus, for every separable von Neumann subalgebra $Q \subseteq D^{\cU}$, there is $\bfn \in \bbN^{S}$ with $A_{\bfn} \subseteq Q' \cap D^{\cU}$.

    For condition~(2), fix $\bfn$.  By \cite[Definition 2.6 and Lemmas 2.9 and 2.10]{BCI17}, $P_{n} \subseteq B$ is $(2, 100)$-residual for every $n$, so for each $s$ there are unitaries $v_{1,s} , v_{2,s} \in B$ such that
    \begin{equation}\label{eq:gap}
        \|b - E_{P_{n_{s}}} (b)\|_{2,\tau}^{2} \leq 100 \bigl(\|[b, v_{1,s}]\|_{2,\tau}^{2} + \|[b, v_{2,s}]\|_{2,\tau}^{2}\bigr) \qquad (b \in B).
    \end{equation}
    Put $v_{i} = (v_{i,s})^{\cU} \in B^{\cU}$ and let $Q \subseteq D^{\cU}$ be the von Neumann algebra generated by $N$, $v_{1}$, and $v_{2}$.  Since $Q$ is countably generated and carries the faithful normal state $\Phi^{\cU} |_{Q}$, it is separable, and Fact~\ref{fact:HMV} gives
    \[
        Q' \cap D^{\cU} \subseteq N' \cap D^{\cU} = B^{\cU} .
    \]
    If $b = (b_{s})^{\cU}$ lies in $Q' \cap D^{\cU}$, then it commutes with $v_{1}$ and $v_{2}$, and applying \eqref{eq:gap} coordinatewise gives $\lim_{s \to \cU} \|b_{s} - E_{P_{n_{s}}} (b_{s})\|_{2,\tau} = 0$.  Hence $b \in A_{\bfn}$, and $Q' \cap D^{\cU} \subseteq A_{\bfn}$.
\end{proof}

\begin{proposition}\label{prop:transfer}
    For every $\alpha \in \{0, 1\}^{\bbN}$ and every $k \geq 1$, the Ocneanu ultrapower $D_{\alpha}^{\cU}$ has $\Vt^{(k)}$ if and only if the tracial ultrapower $B_{\alpha}^{\cU}$ has $\Vt^{(k)}$.
\end{proposition}

\begin{proof}
    By \cite[Lemma 3.3]{BCI17} and Lemma~\ref{lem:residual}, the net \eqref{eq:tails} is residual in both $B_{\alpha}^{\cU}$ and $D_{\alpha}^{\cU}$, so by \cite[Lemma 3.5]{BCI17} we may use it to determine whether $\Vt^{(k)}$ holds in each.  The interval algebras $A'_{\bfm} \cap A_{\bfn}$ and the inclusions between them do not depend on the ambient algebra, and every intermediate von Neumann algebra of an inclusion \eqref{eq:intervals} is a subalgebra of $B_{\alpha}^{\cU}$.  Since $\Vt^{(k)}$ is defined from these data together with the property $\Vt^{(k-1)}$ of the intermediate algebras, which does not refer to the ambient algebra, the two ultrapowers satisfy $\Vt^{(k)}$ simultaneously.
\end{proof}

\begin{corollary}\label{cor:depth}
    For every $\alpha \in \{0, 1\}^{\bbN}$, every $k \geq 1$, and every countably incomplete ultrafilter $\cU$, the ultrapower $D_{\pre{\alpha}}^{\cU}$ has $\Vt^{(k)}$ if and only if $\alpha_{k} = 1$.  Consequently, the factors $D_{\pre{\alpha}}$ have pairwise distinct complete theories.
\end{corollary}

\begin{proof}
    The first assertion follows from Proposition~\ref{prop:transfer} and Fact~\ref{fact:BCI}.  Thus, if $\alpha \neq \beta$, then no countably incomplete ultrapower of $D_{\pre{\alpha}}$ is isomorphic to a countably incomplete ultrapower of $D_{\pre{\beta}}$.

    If the two factors were elementarily equivalent, the Keisler–Shelah theorem would give isomorphic Ocneanu ultrapowers, which may be taken to be over countably incomplete ultrafilters by passing to further ultrapowers if necessary.  This is a contradiction.
\end{proof}

\subsection{Non-fullness, eigenoperators, and universal theories}

By Lemma~\ref{lem:noeigen}, $\cE(D_{\alpha}) = \emptyset$ for every $\alpha$.  To compute the universal theories of the factors $D_{\alpha}$, we first show that McDuff's groups are sofic.

\begin{lemma}\label{lem:sofic}
    For every $\alpha \in \{0, 1\}^{\bbN}$, the group $T_{\alpha} (\mathbb{F}_{2})$ is sofic.  Consequently, $B_{\alpha}$ admits a trace-preserving embedding into $\mathcal{R}^{\cU}$.
\end{lemma}

\begin{proof}
    Since soficity passes to increasing unions and $\mathbb{F}_{2}$ is sofic, it suffices to show that $T_{0} (\Gamma)$ and $T_{1} (\Gamma)$ are sofic whenever $\Gamma$ is.  The group $T_{0} (\Gamma)$ is the graph product of the groups $\Gamma_{i}$ and $\Lambda_{j}$ with respect to the graph in which $\Gamma_{i}$ and $\Gamma_{i'}$ are adjacent for $i \neq i'$, $\Gamma_{i}$ and $\Lambda_{j}$ are adjacent for $i \geq j$, and no two $\Lambda_{j}$ are adjacent, so it is sofic by \cite[Theorem 1.1]{CHR14}.  For $T_{1} (\Gamma)$, let $P$ be the graph product of the groups $\Gamma_{i}$ ($i \geq 1$) and of copies $\Lambda_{j,\pi}$ of $\bbZ$ ($j \geq 1$, $\pi \in \Sym$), where $\Gamma_{i}$ and $\Gamma_{i'}$ are adjacent for $i \neq i'$, $\Lambda_{j,\pi}$ and $\Gamma_{i}$ are adjacent when $i \in \pi(\{j, j + 1, \ldots\})$, and no two of the $\Lambda_{j,\pi}$ are adjacent.  Then $\Sym$ acts on $P$ by permuting the vertex groups, via $\sigma(\Gamma_{i}) = \Gamma_{\sigma(i)}$ and $\sigma(\Lambda_{j,\pi}) = \Lambda_{j,\sigma\pi}$, and comparing presentations shows that $T_{1} (\Gamma) \cong P \rtimes \Sym$, with $\pi \Lambda_{j} \pi^{-1}$ corresponding to $\Lambda_{j,\pi}$.  As $P$ is sofic by \cite[Theorem 1.1]{CHR14} and $\Sym$ is locally finite, hence amenable, $T_{1} (\Gamma)$ is sofic by \cite[Theorem 1(3)]{ES06}.  Finally, sofic groups are hyperlinear, so $B_{\alpha}$ admits a trace-preserving embedding into $\mathcal{R}^{\cU}$.
\end{proof}

\begin{proposition}\label{prop:univ}
    For every $\alpha \in \{0, 1\}^{\bbN}$, the \wstar-probability spaces $(D_{\alpha} , \tau_{\alpha} \otimes \rho)$, $(\mathcal{R} \vnt N, \tau_{\mathcal{R}} \otimes \rho)$, and $(N, \rho)$ have the same universal theory.  In particular, $D_{\alpha}$ has QWEP if and only if $N$ does.
\end{proposition}

\begin{proof}
    Since $B_{\alpha}$ is a \IIone factor, it contains a copy of $\mathcal{R}$, and by Lemma~\ref{lem:sofic} it admits a trace-preserving embedding into $\mathcal{R}^{\cU}$.  Both inclusions are trace-preserving, so they have trace-preserving conditional expectations.  Tensoring with the identity on $N$ gives state-preserving embeddings with expectation
    \[
        \mathcal{R} \vnt N \subseteq B_{\alpha} \vnt N \subseteq \mathcal{R}^{\cU} \vnt N \subseteq (\mathcal{R} \vnt N)^{\cU} ,
    \]
    where the last one is the canonical inclusion determined by $(x_{s})^{\cU} \otimes y \mapsto (x_{s} \otimes y)^{\cU}$, as for $B^{\cU} \subseteq D^{\cU}$ in Section~\ref{subsec:residual}; its range is globally invariant under the modular group of $(\tau_{\mathcal{R}} \otimes \rho)^{\cU}$, since $\mathcal{R}^{\cU} \otimes 1$ lies in the centralizer.  Hence $\sigma^{\mathcal{R} \vnt N} \leq \sigma^{D_{\alpha}} \leq \sigma^{(\mathcal{R} \vnt N)^{\cU}} = \sigma^{\mathcal{R} \vnt N}$ for every universal sentence $\sigma$, and $\Thu(\mathcal{R} \vnt N) = \Thu(N)$ by Proposition~\ref{prop:itpfi}.  The last assertion follows from Fact~\ref{fact:AGH}(1).
\end{proof}

\begin{proof}[Proof of Theorem~\ref{thm:continuum}]
    (1) By Proposition~\ref{prop:powers}, $\lambda$ is the largest element of $\cE(N \vnt \mathcal{R}_{\lambda})$, which depends only on $\Th(N \vnt \mathcal{R}_{\lambda})$.  Hence these theories are pairwise distinct.

    (2) This follows from Corollary~\ref{cor:depth}, Lemma~\ref{lem:noeigen}, and Proposition~\ref{prop:univ}.

    Since there are $2^{\aleph_{0}}$ sequences $\alpha$ and the language is separable, there are exactly $2^{\aleph_{0}}$ complete theories of type \IIIone factors, and by~(2) exactly $2^{\aleph_{0}}$ of them have $\cE = \emptyset$ and the universal theory of $N$.
\end{proof}

\begin{corollary}\label{cor:continuumqwep}
    For every $\alpha \in \{0, 1\}^{\bbN}$, the factor $D_{\alpha}$ is not full, and neither is any type \IIIone factor elementarily equivalent to it.  Consequently, the factors $D_{\pre{\alpha}}$, for $\alpha \in \{0, 1\}^{\bbN}$, are non-full type \IIIone factors with pairwise distinct complete theories, all with the universal theory of $N$, and they have QWEP if and only if $N$ does.  In particular, there are $2^{\aleph_{0}}$ complete theories of non-full type \IIIone factors with QWEP, all with the universal theory of $\Rinf$, and $2^{\aleph_{0}}$ complete theories of non-full type \IIIone factors without QWEP, all with the same universal theory.
\end{corollary}

\begin{proof}
    Since $B_{\alpha}$ is McDuff \cite[proof of Corollary 1.3]{BCI17},
    \[
        D_{\alpha} \vnt \mathcal{R} \cong (B_{\alpha} \vnt \mathcal{R}) \vnt N \cong D_{\alpha}.
    \]
    In particular, $D_{\alpha}$ is not full, and neither is any type \IIIone factor elementarily equivalent to it, by Theorem~\ref{thm:nonfull}.

    The second assertion follows from Theorem~\ref{thm:continuum} and Proposition~\ref{prop:univ}.  For the last assertion, first take $N$ to be the factor of Lemma~\ref{lem:fullqwep}, which is a separable full type \IIIone factor with QWEP, so its universal theory is that of $\Rinf$ by Lemma~\ref{lem:Rinfmin}.  Next take $N$ to be a separable full type \IIIone factor without QWEP, which exists by Corollary~\ref{cor:qwep} applied to the factor of Lemma~\ref{lem:fullqwep}.
\end{proof}

Following Goldbring and Hart \cite{GH17}, Goldbring, Hart, and Towsner \cite{GHT18} gave explicit sentences distinguishing the factors $B_{\alpha}$.  We do not know whether these sentences can be adapted to distinguish the factors $D_{\pre{\alpha}}$.  The factors $N \vnt \mathcal{R}_{\lambda}$ of Theorem~\ref{thm:continuum}(1), on the other hand, are distinguished by the explicit sentences $\kappa_{\lambda,m}$: by Proposition~\ref{prop:powers}, if $\lambda > \lambda'$, then $\kappa_{\lambda,m}$ vanishes in $N \vnt \mathcal{R}_{\lambda}$ for all $m \geq 1$ but not in $N \vnt \mathcal{R}_{\lambda'}$ for some $m \geq 1$.

\begin{remark}\label{rem:continuumstrata}
    By Remark~\ref{rem:absorption}, Theorem~\ref{thm:continuum}(1) produces one theory in each stratum $\mathcal{X}_{\nu}$, while Theorem~\ref{thm:continuum}(2) shows that the bottom stratum $\mathcal{X}_{\emptyset}$ alone contains $2^{\aleph_{0}}$ theories, all with the same universal theory.  By Theorem~\ref{thm:absorb}, no separable \IIIone factor that is elementarily equivalent to some $D_{\alpha}$ absorbs any Powers factor tensorially.  The factors $N \vnt \mathcal{R}_{\nu}$ are not full, since $\mathcal{R}_{\nu}$ is not, and by Proposition~\ref{prop:itpfi} they all have the universal theory of $N$.  So if $N$ has QWEP, Theorem~\ref{thm:continuum}(1) already gives $2^{\aleph_{0}}$ theories of non-full type \IIIone factors with QWEP and the universal theory of $\Rinf$.  Corollary~\ref{cor:continuumqwep} gives such theories inside $\mathcal{X}_{\emptyset}$, together with $2^{\aleph_{0}}$ theories without QWEP sharing a universal theory.
\end{remark}

By Corollary~\ref{cor:univstrata}(3), each stratum $\mathcal{X}_{\nu}$ and the top stratum $\mathcal{X}_{(0,1)}$ contain infinitely many theories, but we do not know whether they are as large as the bottom one.

\begin{question}\label{q:rinf}
    Are there $2^{\aleph_{0}}$ complete theories of type \IIIone factors that absorb $\Rinf$ tensorially?  For a fixed $\nu \in (0,1)$, does $\mathcal{X}_{\nu}$ have cardinality $2^{\aleph_{0}}$?
\end{question}

Consider the factors
\[
    D_{\pre{\alpha}} \vnt \Rinf \cong (B_{\pre{\alpha}} \vnt \Rinf) \vnt N \quad \text{and} \quad D_{\pre{\alpha}} \vnt \mathcal{R}_{\nu} \cong (B_{\pre{\alpha}} \vnt \mathcal{R}_{\nu}) \vnt N.
\]
Their theories belong to $\mathcal{X}_{(0,1)}$ and $\mathcal{X}_{\nu}$ respectively, by Corollary~\ref{cor:trichotomy} and the argument of Proposition~\ref{prop:powers} applied to $B_{\pre{\alpha}} \vnt \mathcal{R}_{\nu}$ in place of $\mathcal{R}_{\nu}$.  By Fact~\ref{fact:HMV}, $N' \cap (D_{\pre{\alpha}} \vnt \Rinf)^\cU = (B_{\pre{\alpha}} \vnt \Rinf)^{\cU}$ and $N' \cap (D_{\pre{\alpha}} \vnt \mathcal{R}_{\nu})^{\cU} = (B_{\pre{\alpha}} \vnt \mathcal{R}_{\nu})^{\cU}$, which reduces the problem to detecting the invariants of Boutonnet, Chifan, and Ioana within these ultrapowers.  The proof of Lemma~\ref{lem:residual} does not apply directly, because $\Rinf$ and $\mathcal{R}_{\nu}$ are not full.  In the type $\mathrm{III}_{\lambda}$ case for $0 < \lambda < 1$, Goldbring and Houdayer took crossed products of McDuff’s factors tensored with $B(\ell^{2})$ via trace-scaling automorphisms, and passed to discrete decompositions of the resulting ultrapowers \cite[Theorem 4.8]{GH22}.  The discrete decomposition used in their argument is not available for type \IIIone factors.

\section{Non-model-completeness}\label{sec:mc}

We complete the suggested proof due to Farah, Jekel, and Pi of the failure of model-completeness for all complete theories of \IIIone factors \cite[Section 6.3]{FJP26}.  Their outline treats the relative commutants of two tuples as definable sets, which they note requires checking that the appropriate sets of left and right bounded elements in these commutants are definable \cite[Section 6.3, footnote 8]{FJP26}, and then separates the types of the tuples using the axiomatizability of type \IIIone factors.  We transfer their matrix spectral gap estimates to tensor products with a \wstar-probability space within the sorts of $\LW$ (Lemma~\ref{lem:tensorgap}).  We use them to identify the relative commutant of one tuple and to separate the types of the two tuples by an explicit formula with two quantifiers (Proposition~\ref{prop:types}), which needs neither the definability of the relative commutants nor the axiomatizability of type \IIIone factors.  In Section~\ref{subsec:lambda}, we carry out the argument for type $\mathrm{III}_{\lambda}$ factors with $0 < \lambda < 1$, under the analogue of the hypothesis that Farah, Jekel, and Pi use for \IIone factors.

\begin{maintheorem}\label{thm:mc}
    If $M$ is a type \IIIone factor, then $\Th(M)$ is not model complete.
\end{maintheorem}

Throughout this section, $M$ is a type \IIIone factor with a faithful normal state $\vp$, $T = \Th(M)$, and $\cU$ is a free ultrafilter on $\bbN$.  For $k \geq 1$ we write $\tr_{k}$ for the normalized trace on $\Mat{k}$, $\|b\|_{2} = \tr_{k} (b^{*} b)^{1/2}$, and $\theta_{k} = \tr_{k} \otimes \vp$, a faithful normal state on $\Mat{k} \vnt M$.

\subsection{A nontracial spectral gap lemma}

The inequality \eqref{eq:tensorgap} below is obtained by tensoring an operator inequality with the identity, as in the proof of \cite[Lemma 4.8]{FJP26} in the tracial setting and in the proof of \cite[Theorem 4.3]{HMV19}, where spectral gap inequalities for full semifinite factors are transferred to tensor products with arbitrary von Neumann algebras equipped with a state.  In addition, we record the symmetric version for $\|\cdot\|^{\#}$ and the fact, which follows from Takesaki’s theorem and \cite[Lemma 2.4]{AAGHS26}, that the conditional expectation preserves the sorts of $\LW$.

\begin{lemma}\label{lem:tensorgap}
    Let $u_{1} , \ldots, u_{d} \in U(\Mat{m})$, let $D \subseteq \Mat{m}$ be a unital $*$-subalgebra commuting with each $u_{j}$, let $e$ be the $\tr_{m}$-preserving conditional expectation onto $D$, and let $C > 0$ be such that
    \begin{equation}\label{eq:matrixgap}
        \|b - e(b)\|_{2}^{2} \leq C \sum_{j = 1}^{d} \|[u_{j} , b]\|_{2}^{2} \qquad (b \in \Mat{m}).
    \end{equation}
    Let $(N, \rho)$ be a \wstar-probability space and put $P = \Mat{m} \vnt N$, $\theta = \tr_{m} \otimes \rho$, $v_{j} = u_{j} \otimes 1$, and $E = e \otimes \mathrm{id}_{N}$.  Then $E$ is a $\theta$-preserving normal conditional expectation of $P$ onto $D \vnt N \subseteq \{v_{1} , \ldots, v_{d}\}' \cap P$,
    \begin{equation}\label{eq:tensorgap}
        \bigl(\|a - E(a)\|_{\theta}^{\#}\bigr)^{2} \leq C \sum_{j = 1}^{d} \bigl(\|[v_{j} , a]\|_{\theta}^{\#}\bigr)^{2} \qquad (a \in P),
    \end{equation}
    and $E(\TB{K}(P, \theta)) \subseteq \TB{K}(P, \theta)$ for every $K > 0$.
\end{lemma}

\begin{proof}
    The first assertion is immediate.  Tensoring the operator inequality \eqref{eq:matrixgap} with the identity on $L^{2} (N, \rho)$, as in the proof of \cite[Theorem 4.3]{HMV19}, gives
    \[
        \|a - E(a)\|_{\theta}^{2} \leq C \sum_{j = 1}^{d} \|[v_{j} , a]\|_{\theta}^{2}.
    \]
    Since each $v_{j}$ is a unitary in the centralizer of $\theta$, applying the same inequality to $a^{*}$ and averaging yields \eqref{eq:tensorgap}.  The final assertion follows from \eqref{eq:expectation}.
\end{proof}

\subsection{Relative commutants}

\begin{lemma}\label{lem:relcomm}
    Let $(C, \psi)$ be a \wstar-probability space, let $\bar{x}$ be a finite tuple of unitaries in the centralizer of $\psi$, and let $Q = \bar{x}' \cap C$.  Then $Q$ is globally invariant under $\sigma^{\psi}$, the inclusion $(Q, \psi|_{Q}) \subseteq (C, \psi)$ is an embedding of \wstar-probability spaces, and $\TB{K}(Q, \psi|_{Q}) = \TB{K}(C, \psi) \cap Q$ for every $K$.  In particular, $\bigcup_{K} \TB{K}(C, \psi) \cap Q$ is strongly dense in $Q$.
\end{lemma}

\begin{proof}
    Since the entries of $\bar{x}$ belong to the centralizer of $\psi$, the algebra $Q$ is globally invariant under $\sigma^{\psi}$.  By Takesaki’s theorem, the inclusion $(Q, \psi|_{Q}) \subseteq (C, \psi)$ is therefore an embedding of \wstar-probability spaces.

    The equality of sorts follows from the characterization of embeddings in \cite[Lemma 2.9]{AAGHS26} and the definitions of the sorts.  The density assertion then follows from \cite[Proposition 2.5]{AAGHS26}.
\end{proof}

\subsection{The random matrix models}\label{subsec:models}

For $n \geq 1$, let $U_{1}^{(n)} , \ldots, U_{4}^{(n)}$ be independent Haar distributed unitaries in $\Mat{n}$, all defined on a probability space $\Omega$.  Following \cite[Section 4]{FJP26}, consider the unitaries
\[
    y_{1}^{(n)} = U_{1}^{(n)} \oplus U_{1}^{(n)} , \qquad y_{2}^{(n)} = U_{2}^{(n)} \oplus U_{2}^{(n)} , \qquad y_{3}^{(n)} = U_{3}^{(n)} \oplus U_{4}^{(n)}
\]
in $\Mat{2n}$, the projection $p = 1 \oplus 0 \in \Mat{2n}$, the algebra $D_{n} = \bbC p + \bbC (1 - p)$, and the $\tr_{2n}$-preserving conditional expectation $f_{n} (b) = \tr_{n} (b_{11}) p + \tr_{n} (b_{22}) (1 - p)$ onto $D_{n}$, where $b_{11}$ and $b_{22}$ are the diagonal blocks of $b$.  Note that $D_{n}$ commutes with each $y_{j}^{(n)}$.

\begin{fact}[{\cite[Corollary 4.7 and the proof of Lemma 4.9]{FJP26}}]\label{fact:FJP}
    Almost surely, there is $n_{0}$ such that for all $n \geq n_{0}$,
    \begin{align}
        \|b - \tr_{n} (b)\|_{2}^{2} & \leq \frac{3}{4} \sum_{j = 1}^{3} \|[U_{j}^{(n)} , b]\|_{2}^{2} \qquad (b \in \Mat{n}), \label{eq:gapX} \\
        \|c - f_{n} (c)\|_{2}^{2} & \leq 7 \sum_{j = 1}^{3} \|[y_{j}^{(n)} , c]\|_{2}^{2} \qquad (c \in \Mat{2n}). \label{eq:gapY}
    \end{align}
\end{fact}

Let
\[
    A_{n} = \Mat{n} \vnt M \qquad \text{and} \qquad B_{n} = \Mat{2n} \vnt M,
\]
with the states $\theta_{n}$ and $\theta_{2n}$, and consider the triples
\begin{align*}
    X^{(n)} & = \bigl(U_{1}^{(n)} \otimes 1, U_{2}^{(n)} \otimes 1, U_{3}^{(n)} \otimes 1\bigr), \\
    \widetilde{X}^{(n)} & = \bigl(U_{1}^{(n)} \otimes 1, U_{2}^{(n)} \otimes 1, U_{4}^{(n)} \otimes 1\bigr)
\end{align*}
in $A_{n}$ and $Y^{(n)} = (y_{1}^{(n)} \otimes 1, y_{2}^{(n)} \otimes 1, y_{3}^{(n)} \otimes 1)$ in $B_{n}$.  Their entries are unitaries in the centralizers of $\theta_{n}$ and $\theta_{2n}$, so they lie in the sort $\TB{1}$ \cite[Corollary 2.12]{AG26}.  Let
\[
    (\bA, \vp^{\bA}) = \prod_{\cU} (A_{n} , \theta_{n}) \qquad \text{and} \qquad (\bB, \vp^{\bB}) = \prod_{\cU} (B_{n} , \theta_{2n})
\]
be the Ocneanu ultraproducts, and let $X = (X^{(n)})^{\cU}$ and $\widetilde{X} = (\widetilde{X}^{(n)})^{\cU}$ in $\bA$ and $Y = (Y^{(n)})^{\cU}$ in $\bB$ be the corresponding triples, whose entries are unitaries in the centralizers of $\vp^{\bA}$ and $\vp^{\bB}$.  For each $k$, the algebra $\Mat{k} \vnt M$ is a type \IIIone factor isomorphic to $M$, since $e_{11} \otimes 1$ is equivalent to $1$ in it.  By Fact~\ref{fact:stateindep} and the remark following it, $(\Mat{k} \vnt M, \theta_{k})$ is a model of $T$, and hence so are $\bA$ and $\bB$ by \L{}o\'{s}’s theorem.

\begin{lemma}\label{lem:sametype}
    Almost surely, the triples $X$ and $\widetilde{X}$ have the same type in $\bA$.
\end{lemma}

\begin{proof}
    For an $\LW$-formula $\vartheta(\bar{x})$ with $\bar{x}$ a triple of variables of sort $\TB{1}$, the functions $g_{n} (V_{1} , V_{2} , V_{3}) = \vartheta^{A_{n}} (V_{1} \otimes 1, V_{2} \otimes 1, V_{3} \otimes 1)$ on $U(\Mat{n})^{3}$ are uniformly continuous for $\|\cdot\|_{2}$ with a modulus independent of $n$, since $\|(V - W) \otimes 1\|_{\theta_{n}}^{\#} = \|V - W\|_{2}$.  The proof of \cite[Lemma 4.2]{FJP26} uses only this property, so, as the triples $(U_{1}^{(n)} , U_{2}^{(n)} , U_{3}^{(n)})$ and $(U_{1}^{(n)} , U_{2}^{(n)} , U_{4}^{(n)})$ have the same distributions, the limits of $g_{n}$ along $\cU$ at these two sequences of triples almost surely coincide.  Since $\LW$ is separable, there is a countable set of formulas in $\bar{x}$ that is uniformly dense among all such formulas.  Applying the above to each formula in this set, the lemma follows by \L{}o\'{s}’s theorem.
\end{proof}

From now on, we fix an outcome in $\Omega$ for which the conclusions of Fact~\ref{fact:FJP} and Lemma~\ref{lem:sametype} hold, and put $Q_{X} = \{X_{1} , X_{2} , X_{3}\}' \cap \bA$.

For a triple $\bar{x}$ and $z$ of sort $\TB{1}$, put
\[
    \chi(\bar{x}, z) = \Bigl(\sum_{j = 1}^{3} \bigl(\|[x_{j} , z]\|_{\vp}^{\#}\bigr)^{2}\Bigr)^{1/2} ,
\]
and for $p$ of sort $\TB{1}$ let $d(\bar{x}, p)$ be the maximum of $\|p - p^{*}\|_{\vp}^{\#}$, $\|p^{2} - p\|_{\vp}^{\#}$, $|\vp(p) - \frac{1}{2}|$, and $\|[x_{j} , p]\|_{\vp}^{\#}$ for $j = 1, 2, 3$.  Consider the formula
\[
    \Theta(\bar{x}) = \inf_{p \in \TB{1}} \sup_{z \in \TB{1}} \max\bigl\{d(\bar{x}, p), \ \|[p, z]\|_{\vp}^{\#} - 6 \chi(\bar{x}, z)\bigr\}.
\]
It expresses that some projection with state value $\frac{1}{2}$ commutes with $\bar{x}$ and commutes with every $z$ up to a fixed multiple of the defect of $z$ commuting with $\bar{x}$.

\begin{proposition}\label{prop:types}
    \begin{enumerate}
        \item $(Q_{X} , \vp^{\bA} |_{Q_{X}})$ is isomorphic to $(M, \vp)^{\cU}$ as a \wstar-probability space.  In particular, $Q_{X}$ is a type \IIIone factor.
        \item $\Theta^{\bB} (Y) = 0$ and $\Theta^{\bA} (X) > 0$.
    \end{enumerate}
    Consequently, $\tp^{\bA} (X) \neq \tp^{\bB} (Y)$.
\end{proposition}

\begin{proof}
    Let $E_{n} = \tr_{n} \otimes \mathrm{id}_{M}$ on $A_{n}$ and $F_{n} = f_{n} \otimes \mathrm{id}_{M}$ on $B_{n}$.  For $n \geq n_{0}$, Lemma~\ref{lem:tensorgap} applies to $A_{n}$ with $u_{j} = U_{j}^{(n)}$, $D = \bbC 1$, $E = E_{n}$, and $C = 3/4$ by \eqref{eq:gapX}, and to $B_{n}$ with $u_{j} = y_{j}^{(n)}$, $D = D_{n}$, $E = F_{n}$, and $C = 7$ by \eqref{eq:gapY}.

    (1) Let $c \in \TB{K}(\bA, \vp^{\bA}) \cap Q_{X}$.  By Fact~\ref{fact:base}, $c = (c_{n})^{\cU}$ with $c_{n} \in \TB{K}(A_{n} , \theta_{n})$.  By Lemma~\ref{lem:tensorgap}, for $n \geq n_{0}$ the element $E_{n} (c_{n})$ lies in $\TB{K}(A_{n} , \theta_{n})$ and
    \[
        \bigl(\|c_{n} - E_{n} (c_{n})\|_{\theta_{n}}^{\#}\bigr)^{2} \leq \frac{3}{4} \sum_{j = 1}^{3} \bigl(\|[U_{j}^{(n)} \otimes 1, c_{n}]\|_{\theta_{n}}^{\#}\bigr)^{2}.
    \]
    Along $\cU$, the right side tends to $\frac{3}{4} \sum_{j} (\|[X_{j} , c]\|_{\vp^{\bA}}^{\#})^{2} = 0$, so $c = (E_{n} (c_{n}))^{\cU}$.

    The map $j_{n} \colon M \to A_{n}$, $j_{n} (a) = 1 \otimes a$, is an embedding of \wstar-probability spaces whose range is the range of $E_{n}$.  By \cite[Lemma 2.9 and the proof of Theorem 6.1]{AAGHS26} and Fact~\ref{fact:base}, $J = \prod_{\cU} j_{n} \colon (M, \vp)^{\cU} \to \bA$ is an embedding of $\LW$-structures, and its range is contained in $Q_{X}$.  Conversely, if $c \in \TB{K}(\bA, \vp^{\bA}) \cap Q_{X}$, then $c = (E_{n} (c_{n}))^{\cU}$ as above, and $E_{n} (c_{n}) = j_{n} (a_{n})$ with $a_{n} \in \TB{K}(M, \vp)$ because $j_{n}$ is a state-preserving injective $*$-homomorphism, so $c = J((a_{n})^{\cU})$.  By Lemma~\ref{lem:relcomm}, $\TB{K}(Q_{X} , \vp^{\bA} |_{Q_{X}}) = \TB{K}(\bA, \vp^{\bA}) \cap Q_{X}$, so $J$ is an isomorphism of $\LW$-structures from $(M, \vp)^{\cU}$ onto $(Q_{X} , \vp^{\bA} |_{Q_{X}})$.  By Fact~\ref{fact:AH}(1), $M^{\cU}$ has strictly homogeneous, and in particular homogeneous, state space, so it is a type \IIIone factor by Fact~\ref{fact:AH}(2).

    (2) Let $n \geq n_{0}$ and put $p_{n} = p \otimes 1 \in B_{n}$.  This is a projection in the centralizer of $\theta_{2n}$, so it and the unitary $2 p_{n} - 1$ both lie in $\TB{1}(B_{n} , \theta_{2n})$.  It commutes with the entries of $Y^{(n)}$ and $\theta_{2n} (p_{n}) = 1/2$, so $d(Y^{(n)} , p_{n}) = 0$.  Let $z \in \TB{1}(B_{n} , \theta_{2n})$.  Then $F_{n} (z) \in D_{n} \vnt M$ commutes with $p_{n}$, so by \eqref{eq:twosided} and \eqref{eq:tensorgap},
    \begin{align*}
        \|[p_{n} , z]\|_{\theta_{2n}}^{\#} & = \|[p_{n} , z - F_{n} (z)]\|_{\theta_{2n}}^{\#} \leq 2 \|z - F_{n} (z)\|_{\theta_{2n}}^{\#} \\
        & \leq 2 \sqrt{7} \chi(Y^{(n)} , z) \leq 6 \chi(Y^{(n)} , z).
    \end{align*}
    Hence $\Theta^{B_{n}} (Y^{(n)}) = 0$ for $n \geq n_{0}$, and $\Theta^{\bB} (Y) = 0$ by \L{}o\'{s}’s theorem.

    Suppose that $\Theta^{\bA} (X) = 0$.  As $\cU$ is countably incomplete, $\bA$ is $\aleph_{1}$-saturated \cite[Proposition 7.6]{BBHU08}, so the infimum defining $\Theta^{\bA} (X)$ is attained: there is $P \in \TB{1}(\bA, \vp^{\bA})$ with $d(X, P) = 0$ and $\|[P, z]\|_{\vp^{\bA}}^{\#} \leq 6 \chi(X, z)$ for every $z \in \TB{1}(\bA, \vp^{\bA})$.  Then $P$ is a projection in $Q_{X}$ with $\vp^{\bA} (P) = 1/2$, and $P$ commutes with $\TB{1}(\bA, \vp^{\bA}) \cap Q_{X}$, hence with $\bigcup_{K} \TB{K}(\bA, \vp^{\bA}) \cap Q_{X}$, as $\TB{K} = K \TB{1}$.  This union is strongly dense in $Q_{X}$ by Lemma~\ref{lem:relcomm}, since the entries of $X$ are unitaries in the centralizer of $\vp^{\bA}$.  So $P$ is a central projection of $Q_{X}$ different from $0$ and $1$, contradicting~(1).  Hence $\Theta^{\bA} (X) > 0$, and $\Theta$ separates the types of $X$ and $Y$.
\end{proof}

\subsection{The existential comparison}\label{subsec:existential}

\begin{lemma}\label{lem:existential}
    For every $\inf$-formula $f(\bar{x})$, with $\bar{x}$ a triple of variables of sort $\TB{1}$, we have $f^{\bB} (Y) \leq f^{\bA} (X)$.
\end{lemma}

\begin{proof}
    Write $f(\bar{x}) = \inf_{\bar{z}} g(\bar{x}, \bar{z})$, where $g$ is quantifier-free.  Fix $\varepsilon > 0$ and choose $Z$ in $\bA$ such that
    \[
        g^{\bA} (X, Z) \leq f^{\bA} (X) + \varepsilon.
    \]
    Let $\bA_{0} \preceq \bA$ be a separable elementary substructure containing $X$ and $Z$.  By Lemma~\ref{lem:sametype} and countable saturation, there is an elementary embedding $j \colon \bA_{0} \to \bA$ sending $X$ to $\widetilde{X}$.

    Equip $\bA \oplus \bA$ with the state $\frac{1}{2} (\vp^{\bA} \oplus \vp^{\bA})$.  The map
    \[
        \bA_{0} \longrightarrow \bA \oplus \bA, \qquad a \longmapsto a \oplus j(a),
    \]
    is state-preserving and intertwines the modular groups, so it is an embedding of \wstar-probability spaces.

    Moreover, the coordinatewise block-diagonal embeddings
    \[
        A_{n} \oplus A_{n} \longrightarrow B_{n}
    \]
    induce an embedding $\bA \oplus \bA \to \bB$ sending $X \oplus \widetilde{X}$ to $Y$, since Ocneanu ultraproducts commute with finite direct sums equipped with the averaged states.

    Composing these embeddings gives an embedding $k \colon \bA_{0} \to \bB$ with $k(X) = Y$.  Consequently,
    \begin{align*}
        f^{\bB} (Y) & \leq g^{\bB} (Y, k(Z)) \\
        & = g^{\bA_{0}} (X, Z) \\
        & \leq f^{\bA} (X) + \varepsilon.
    \end{align*}
    Letting $\varepsilon \to 0$ proves the claim.
\end{proof}

\begin{proof}[Proof of Theorem~\ref{thm:mc}]
    Both $\bA$ and $\bB$ are models of $T$.  By Lemma~\ref{lem:existential}, $f^{\bB} (Y) \leq f^{\bA} (X)$ for every $\inf$-formula $f$.  If $T$ were model complete, then \cite[Lemma 2.3]{FJP26} would give $\tp^{\bB} (Y) = \tp^{\bA} (X)$, contradicting Proposition~\ref{prop:types}.
\end{proof}

\begin{remark}
    The random matrix input above, namely Fact~\ref{fact:FJP} and the concentration argument behind Lemma~\ref{lem:sametype}, is due to Farah, Jekel, and Pi, and the overall strategy is the one they outline in \cite[Section 6.3]{FJP26}.  What we add is the verification that the argument can be carried out in $\LW$.  Lemma~\ref{lem:tensorgap} transfers their estimates to $\Mat{n} \vnt M$ within the sorts of $\LW$, and Proposition~\ref{prop:types} uses them to identify $Q_{X}$ and to separate the two tuples by the formula $\Theta$, which replaces the definability of the relative commutants and the appeal to axiomatizability in their outline.  As in the tracial case \cite[Section 4.5]{FJP26}, the separating formula has two quantifiers.  We only show that $\Theta^{\bA} (X)$ is positive, without an explicit lower bound, which suffices for Theorem~\ref{thm:mc}.  For type $\mathrm{III}_{\lambda}$ factors with $0 < \lambda < 1$, Fact~\ref{fact:stateindep} is unavailable, so $(\Mat{n} \vnt M, \theta_{n})$ need not be elementarily equivalent to $(M, \vp)$; compare \cite[Section 6.3]{FJP26}.  We treat this case in Section~\ref{subsec:lambda}.
\end{remark}

\subsection{Type \texorpdfstring{$\mathrm{III}_{\lambda}$}{III-lambda} factors}\label{subsec:lambda}

In this subsection we drop the standing assumption that $M$ is of type $\mathrm{III}_{1}$, and fix $0 < \lambda < 1$.  Farah, Jekel, and Pi do not know whether their argument goes through for type $\mathrm{III}_{\lambda}$ factors, as it needs models of the form $(\Mat{n}, \tr_{n}) \otimes (M, \vp)$ \cite[Section 6.3]{FJP26}.  We find such tensor decompositions inside iterated ultrapowers, using matrix units in the centralizer of the state, under the following analogue of their hypothesis for \IIone factors \cite[Theorem B]{FJP26}.  Recall that an embedding of \wstar-probability spaces is a state-preserving unital injective normal $*$-homomorphism whose range is the range of a state-preserving normal conditional expectation.  By Takesaki’s theorem \cite{Ta72}, the last condition holds exactly when the range is invariant under the modular group, and embeddings intertwine the modular groups.

\begin{theorem}\label{thm:mclambda}
    Let $0 < \lambda < 1$, let $M$ be a type $\mathrm{III}_{\lambda}$ factor with a faithful normal state $\vp$, and suppose that $(\Mat{2} \vnt M, \tr_{2} \otimes \vp)$ embeds into $(M, \vp)^{\cU}$ for some free ultrafilter $\cU$ on $\bbN$.  Then $\Th(M, \vp)$ is not model complete.
\end{theorem}

\begin{lemma}\label{lem:matrix}
    Let $(A, \alpha)$ and $(B, \beta)$ be \wstar-probability spaces, let $m \geq 1$, and let $\cU$ be a free ultrafilter on $\bbN$.
    \begin{enumerate}
        \item Let $\pi \colon \Mat{m} \to A$ be a unital $*$-homomorphism whose range lies in the centralizer of $\alpha$, and let $D = \pi(\Mat{m})' \cap A$.  Then $\alpha \circ \pi = \tr_{m}$, and $c \otimes d \mapsto \pi(c) d$ is an isomorphism of \wstar-probability spaces from $(\Mat{m} \vnt D, \tr_{m} \otimes \alpha|_{D})$ onto $(A, \alpha)$.  If $A$ is a type $\mathrm{III}_{\lambda}$ factor, then so is $D$.
        \item The Ocneanu ultrapower of $(\Mat{m} \vnt A, \tr_{m} \otimes \alpha)$ is $(\Mat{m} \vnt A^{\cU} , \tr_{m} \otimes \alpha^{\cU})$, computed entrywise.
        \item If $\iota \colon (A, \alpha) \to (B, \beta)$ is an embedding of \wstar-probability spaces, then so is $\iota^{\cU} \colon (A, \alpha)^{\cU} \to (B, \beta)^{\cU}$, $(a_{k})^{\cU} \mapsto (\iota(a_{k}))^{\cU}$.
    \end{enumerate}
\end{lemma}

\begin{proof}
    (1) The usual matrix-unit decomposition gives an isomorphism
    \[
        \Mat{m} \vnt D \longrightarrow A, \qquad c \otimes d \longmapsto \pi(c) d.
    \]
    Since the matrix units belong to the centralizer of $\alpha$, this isomorphism identifies $\alpha$ with $\tr_{m} \otimes \alpha|_{D}$.  Moreover, $D$ is isomorphic to a corner of $A$, which gives the assertion about type.

    (2) Both the Ocneanu ideal and its normalizer for a fixed matrix amplification are computed entrywise.

    (3) This follows by \cite[Theorem 6.1]{AAGHS26} and functoriality of model-theoretic ultrapowers under embeddings.
\end{proof}

\begin{proof}[Proof of Theorem~\ref{thm:mclambda}]
    Let $T = \Th(M, \vp)$, and let $T_{\lambda}$ be the theory axiomatizing \wstar-probability spaces whose underlying algebra is a type $\mathrm{III}_{\lambda}$ factor \cite[Proposition 8.8]{AAGHS26}.  Put $(M^{(0)} , \vp^{(0)}) = (M, \vp)$ and $(M^{(k+1)} , \vp^{(k+1)}) = (M^{(k)} , \vp^{(k)})^{\cU}$, which are models of $T$.  Starting from the given embedding $\iota_{0}$ and taking ultrapowers, Lemma~\ref{lem:matrix}(2) and~(3) give embeddings $\iota_{k} \colon (\Mat{2} \vnt M^{(k)} , \tr_{2} \otimes \vp^{(k)}) \to (M^{(k+1)} , \vp^{(k+1)})$.  Identify $\Mat{2^{k+1}}$ with $M_{2} (\Mat{2^{k}})$ and define unital $*$-homomorphisms $\pi_{k} \colon \Mat{2^{k}} \to M^{(k)}$ by $\pi_{0} (c) = c 1$ and $\pi_{k+1} = \iota_{k} \circ (\mathrm{id} \otimes \pi_{k})$.  Since $\iota_{k}$ intertwines the modular groups, the range of $\pi_{k}$ lies in the centralizer of $\vp^{(k)}$ by induction.

    Let $n = 2^{k}$.  By Lemma~\ref{lem:matrix}(1), $\pi_{k}$ and $\pi_{k+1}$ identify $(M^{(k)} , \vp^{(k)})$ with $(\Mat{n} \vnt N_{k} , \tr_{n} \otimes \nu_{k})$ and $(M^{(k+1)} , \vp^{(k+1)})$ with $(\Mat{2n} \vnt C_{k} , \tr_{2n} \otimes \gamma_{k})$, where $N_{k}$ and $C_{k}$ are the relative commutants of their ranges with the restricted states $\nu_{k}$ and $\gamma_{k}$, and $N_{k}$ is a type $\mathrm{III}_{\lambda}$ factor.  We run Sections~\ref{subsec:models} and~\ref{subsec:existential} with $A_{n} = M^{(k)}$, $B_{n} = M^{(k+1)}$, $\theta_{n} = \vp^{(k)}$, and $\theta_{2n} = \vp^{(k+1)}$, using these identifications and taking ultraproducts over $k$ along $\cU$.  Then $\bA$ and $\bB$ are models of $T$, and the arguments go through with $(N_{k} , \nu_{k})$ and $(C_{k} , \gamma_{k})$ in place of $(M, \vp)$ in $A_{n}$ and $B_{n}$, except at two points.  First, Proposition~\ref{prop:types}(1) becomes $Q_{X} \cong \prod_{\cU} (N_{k} , \nu_{k})$, which is a model of $T_{\lambda}$ by \L{}o\'{s}’s theorem and hence a factor, and the proof of Proposition~\ref{prop:types}(2) then applies verbatim.  Second, in Lemma~\ref{lem:existential}, the block diagonal map $A_{n} \oplus A_{n} \to \Mat{2} \vnt A_{n}$ followed by $\iota_{k}$ replaces the block-diagonal embedding $A_{n} \oplus A_{n} \to B_{n}$.  It is an embedding, and it maps $X^{(n)} \oplus \widetilde{X}^{(n)}$ to $Y^{(n)}$ because $\pi_{k+1} = \iota_{k} \circ (\mathrm{id} \otimes \pi_{k})$.  The conclusion follows from \cite[Lemma 2.3]{FJP26} as in the proof of Theorem~\ref{thm:mc}.
\end{proof}

\begin{corollary}\label{cor:mcduff}
    Let $0 < \lambda < 1$ and let $M$ be a separable $\mathrm{III}_{\lambda}$ factor such that $M \cong M \vnt \mathcal{R}$.  Then for every faithful normal state $\vp$ on $M$, the theory $\Th(M, \vp)$ is not model complete.
\end{corollary}

\begin{proof}
    Fix a free ultrafilter $\cU$ on $\bbN$.  By \cite[Theorem 2.2.1]{Co75}, Connes’s asymptotic centralizer $M_{\cU}$ is of type $\mathrm{II}_{1}$, so it contains matrix units $f_{ij}$ ($i, j = 1, 2$) with $f_{11} + f_{22} = 1$.  By \cite[Proposition 4.35 and Lemma 4.36]{AH14}, $M_{\cU} \subseteq M' \cap (M^{\cU})_{\vp^{\cU}}$, so $\vp^{\cU}$ restricts to $\tr_{2}$ on the span of the $f_{ij}$.  Applying \cite[Proposition 1.1.2(b)]{Co75} to the functional $\vp(x \, \cdot)$ gives $\vp^{\cU} (x y) = \vp(x) \vp^{\cU} (y)$ for $x \in M$ and $y \in M_{\cU}$.  Hence $\iota(\sum_{i,j} e_{ij} \otimes x_{ij}) = \sum_{i,j} f_{ij} x_{ij}$ defines a unital $*$-homomorphism $\iota \colon \Mat{2} \vnt M \to M^{\cU}$ with $\vp^{\cU} \circ \iota = \tr_{2} \otimes \vp$, which is injective and normal since these states are faithful and normal.  Its range is invariant under $\sigma^{\vp^{\cU}}$, which fixes each $f_{ij}$ and restricts to $\sigma^{\vp}$ on $M$ by \cite[Theorem 4.1]{AH14}, so $\iota$ is an embedding of \wstar-probability spaces.  Theorem~\ref{thm:mclambda} now applies.
\end{proof}

As a special case, if $P$ is a separable $\mathrm{III}_{\lambda}$ factor, then $\Th(P \vnt \mathcal{R}, \psi)$ is not model complete for any faithful normal state $\psi$ on $P \vnt \mathcal{R}$.

\begin{remark}\label{rem:lambda}
    The proof of Theorem~\ref{thm:mclambda} also works for $\lambda = 1$, with $\Tiii$ in place of $T_{\lambda}$.  Its hypothesis then always holds, since $(\Mat{2} \vnt M, \tr_{2} \otimes \vp) \cong (M, \psi)$ for some faithful normal state $\psi$, and $(M, \psi)$ embeds diagonally into $(M, \psi)^{\cU} \cong (M, \vp)^{\cU}$ by Fact~\ref{fact:stateindep}.  For $0 < \lambda < 1$, the hypothesis implies that $(\Mat{2} \vnt M, \tr_{2} \otimes \vp)$ and $(M, \vp)$ have the same universal theory, as $x \mapsto 1 \otimes x$ embeds the latter into the former.  For \IIone factors, the analogous hypothesis is equivalent to $\operatorname{Th}_{\exists} (M^{t}) = \operatorname{Th}_{\exists} (M)$, and it is unknown whether it can fail \cite[Sections 1.2 and 6.2]{FJP26}.  We do not know whether it can fail for type $\mathrm{III}_{\lambda}$ factors.  Since McDuff factors are not full, Theorem~\ref{thm:nonfull} shows that Corollary~\ref{cor:mcduff} says nothing about full type $\mathrm{III}_{\lambda}$ factors.  The case $\lambda = 0$ is excluded.  The class of type $\mathrm{III}_{0}$ factors is not axiomatizable \cite[Corollary 8.6]{AAGHS26}, and the Ocneanu ultrapower of a type $\mathrm{III}_{0}$ factor is never a factor \cite[Section 6.3]{AH14}.  So in the proof of Theorem~\ref{thm:mclambda}, neither the algebras $M^{(k)}$ with $k \geq 1$ nor $Q_{X}$ would be factors, and the proof that $\Theta^{\bA} (X) > 0$ would not apply.
\end{remark}


\begin{thebibliography}{99}

\bibitem{AAGHS26} H.~Ando, J.~Arulseelan, I.~Goldbring, B.~Hart, and T.~Sinclair, \emph{Totally bounded elements in $W^*$-probability spaces}, preprint, arXiv:2501.14153, 2026.

\bibitem{AG26} H.~Ando and I.~Goldbring, \emph{Model theory and Connes' bicentralizer problem}, preprint, arXiv:2605.12776, 2026.

\bibitem{AH14} H.~Ando and U.~Haagerup, \emph{Ultraproducts of von Neumann algebras}, J. Funct. Anal. \textbf{266} (2014), 6842–6913.

\bibitem{AHW16} H.~Ando, U.~Haagerup, and C.~Winsl\o w, \emph{Ultraproducts, QWEP von Neumann algebras, and the Effros–Mar\'{e}chal topology}, J. Reine Angew. Math. \textbf{715} (2016), 231–250.

\bibitem{AW68} H.~Araki and E.~J.~Woods, \emph{A classification of factors}, Publ. Res. Inst. Math. Sci. Ser. A \textbf{4} (1968), 51–130.

\bibitem{AGH24} J.~Arulseelan, I.~Goldbring, and B.~Hart, \emph{The undecidability of having the QWEP}, J. Operator Theory \textbf{92} (2024), 349–362.

\bibitem{BBHU08} I.~Ben Yaacov, A.~Berenstein, C.~W.~Henson, and A.~Usvyatsov, \emph{Model theory for metric structures}, in: Model theory with applications to algebra and analysis, Vol.~2, London Math. Soc. Lecture Note Ser. \textbf{350}, Cambridge Univ. Press, Cambridge, 2008, 315–427.

\bibitem{BYP10} I.~Ben Yaacov and A.~P.~Pedersen, \emph{A proof of completeness for continuous first-order logic}, J. Symbolic Logic \textbf{75} (2010), 168–190.

\bibitem{BCI17} R.~Boutonnet, I.~Chifan, and A.~Ioana, \emph{$\mathrm{II}_1$ factors with nonisomorphic ultrapowers}, Duke Math. J. \textbf{166} (2017), 2023–2051.

\bibitem{Cam23} C.~Camrud, \emph{Generalized effective completeness for continuous logic}, J. Log. Anal. \textbf{15} (2023), Paper No. 4.

\bibitem{CHR14} L.~Ciobanu, D.~F.~Holt, and S.~Rees, \emph{Sofic groups: graph products and graphs of groups}, Pacific J. Math. \textbf{271} (2014), 53–64.

\bibitem{Co74} A.~Connes, \emph{Almost periodic states and factors of type $\mathrm{III}_{1}$}, J. Funct. Anal. \textbf{16} (1974), 415–445.

\bibitem{Co75} A.~Connes, \emph{Outer conjugacy classes of automorphisms of factors}, Ann. Sci. \'{E}cole Norm. Sup. (4) \textbf{8} (1975), 383–419.

\bibitem{CHS85} A.~Connes, U.~Haagerup, and E.~St\o rmer, \emph{Diameters of state spaces of type III factors}, in: Operator algebras and their connections with topology and ergodic theory (Bu\c{s}teni, 1983), Lecture Notes in Math. \textbf{1132}, Springer, Berlin, 1985, 91–116.

\bibitem{CS78} A.~Connes and E.~St\o rmer, \emph{Homogeneity of the state space of factors of type $\mathrm{III}_1$}, J. Funct. Anal. \textbf{28} (1978), 187–196.

\bibitem{Dab19} Y.~Dabrowski, \emph{Continuous model theories for von Neumann algebras}, J. Funct. Anal. \textbf{277} (2019), 108308.

\bibitem{DM23} R.~G.~Downey and A.~G.~Melnikov, \emph{Computably compact metric spaces}, Bull. Symb. Log. \textbf{29} (2023), 170–263.

\bibitem{ES06} G.~Elek and E.~Szab\'{o}, \emph{On sofic groups}, J. Group Theory \textbf{9} (2006), 161–171.

\bibitem{FHS13} I.~Farah, B.~Hart, and D.~Sherman, \emph{Model theory of operator algebras I: Stability}, Bull. London Math. Soc. \textbf{45} (2013), 825–838.

\bibitem{FHS14} I.~Farah, B.~Hart, and D.~Sherman, \emph{Model theory of operator algebras II: Model theory}, Israel J. Math. \textbf{201} (2014), 477–505.

\bibitem{FHS14b} I.~Farah, B.~Hart, and D.~Sherman, \emph{Model theory of operator algebras III: Elementary equivalence and $\mathrm{II}_1$ factors}, Bull. London Math. Soc. \textbf{46} (2014), 609–628.

\bibitem{FJP26} I.~Farah, D.~Jekel, and J.~Pi, \emph{Quantum expanders and quantifier reduction for tracial von Neumann algebras}, J. Symbolic Logic \textbf{91} (2026), 776–812.

\bibitem{GH17} I.~Goldbring and B.~Hart, \emph{On the theories of McDuff’s $\mathrm{II}_1$ factors}, Int. Math. Res. Not. IMRN (2017), no.~18, 5609–5628.

\bibitem{GH24} I.~Goldbring and B.~Hart, \emph{The universal theory of the hyperfinite $\mathrm{II}_1$ factor is not computable}, Bull. Symb. Log. \textbf{30} (2024), 181–198.

\bibitem{GHT18} I.~Goldbring, B.~Hart, and H.~Towsner, \emph{Explicit sentences distinguishing McDuff’s $\mathrm{II}_1$ factors}, Israel J. Math. \textbf{227} (2018), 365–377.

\bibitem{GH22} I.~Goldbring and C.~Houdayer, \emph{Existentially closed $W^*$-probability spaces}, Math. Z. \textbf{301} (2022), 3787–3816.

\bibitem{Ha75} U.~Haagerup, \emph{The standard form of von Neumann algebras}, Math. Scand. \textbf{37} (1975), 271–283.

\bibitem{HS90} U.~Haagerup and E.~St\o rmer, \emph{Equivalence of normal states on von Neumann algebras and the flow of weights}, Adv. Math. \textbf{83} (1990), 180–262.

\bibitem{HMV19} C.~Houdayer, A.~Marrakchi, and P.~Verraedt, \emph{Fullness and Connes' $\tau$ invariant of type III tensor product factors}, J. Math. Pures Appl. \textbf{121} (2019), 113–134.

\bibitem{JS72} C.~G.~Jockusch and R.~I.~Soare, \emph{$\Pi_{1}^{0}$ classes and degrees of theories}, Trans. Amer. Math. Soc. \textbf{173} (1972), 33–56.

\bibitem{Ma19} A.~Marrakchi, \emph{Spectral gap characterization of full type III factors}, J. Reine Angew. Math. \textbf{753} (2019), 193–210.

\bibitem{Ma20} A.~Marrakchi, \emph{Full factors, bicentralizer flow and approximately inner automorphisms}, Invent. Math. \textbf{222} (2020), 375–398.

\bibitem{McD69} D.~McDuff, \emph{Uncountably many $\mathrm{II}_1$ factors}, Ann. of Math. (2) \textbf{90} (1969), 372–377.

\bibitem{Nou06} A.~Nou, \emph{Asymptotic matricial models and QWEP property for $q$-Araki–Woods algebras}, J. Funct. Anal. \textbf{232} (2006), 295–327.

\bibitem{PT73} G.~K.~Pedersen and M.~Takesaki, \emph{The Radon–Nikodym theorem for von Neumann algebras}, Acta Math. \textbf{130} (1973), 53–87.

\bibitem{Shl97} D.~Shlyakhtenko, \emph{Free quasi-free states}, Pacific J. Math. \textbf{177} (1997), 329–368.

\bibitem{Ta72} M.~Takesaki, \emph{Conditional expectations in von Neumann algebras}, J. Funct. Anal. \textbf{9} (1972), 306–321.
\end{thebibliography}
\end{document}